\documentclass[10pt]{amsart}

\usepackage{amsfonts}
\usepackage{mathrsfs}
\usepackage{amscd}
\usepackage{amsmath}
\usepackage{amssymb}
\usepackage{latexsym}
\usepackage{lscape}
\usepackage{xypic}
\usepackage{comment}
\usepackage{amscd}
\usepackage{wasysym}  
\IfFileExists{stmaryrd.sty}{\usepackage{stmaryrd}}{}  
\usepackage{tikz}
\usetikzlibrary{arrows.meta}
\tikzset{
  strand vertex/.style={circle,fill=white,inner sep=1pt,minimum size=6mm},
  initial index/.style={strand vertex,draw,thin},
  strand arrow/.style={-{Stealth[length=1.6mm,width=1.2mm]},semithick}
}
\usepackage{appendix}
\usepackage{geometry}
\usepackage[nice]{nicefrac}
\IfFileExists{dsfont.sty}{\usepackage{dsfont}}{}
\usepackage{tikz-cd} 

\usepackage[pagebackref,hyperindex,linktocpage=true]{hyperref}
\hypersetup{
    colorlinks,
    linkcolor={red!50!black},
    citecolor={blue!50!black},
    urlcolor={blue!80!black}
}

\usepackage{color}

\newtheorem{thm}{Theorem}[section]

\newtheorem{prop}[thm]{Proposition}
\newtheorem{lem}[thm]{Lemma}

\newtheorem{lem-def}[thm]{Lemma-Definition}

\theoremstyle{definition}

\newtheorem{ex}[thm]{Example}

\newtheorem{dfn}[thm]{Definition}

\numberwithin{equation}{section}

\newcommand{\nc}{\newcommand}

\nc{\on}{\operatorname}
\nc{\fraka}{{\mathfrak a}} \nc{\bba}{{\mathbf a}}
\nc{\frakb}{{\mathfrak b}}
\nc{\frakc}{{\mathfrak c}}
\nc{\frakd}{{\mathfrak d}}
\nc{\frake}{{\mathfrak e}}
\nc{\frakf}{{\mathfrak f}}
\nc{\frakg}{{\mathfrak g}}
\nc{\frakh}{{\mathfrak h}}
\nc{\fraki}{{\mathfrak i}}
\nc{\frakj}{{\mathfrak j}}
\nc{\frakk}{{\mathfrak k}}
\nc{\frakl}{{\mathfrak l}}
\nc{\frakm}{{\mathfrak m}}
\nc{\frakn}{{\mathfrak n}}
\nc{\frako}{{\mathfrak o}}
\nc{\frakp}{{\mathfrak p}}
\nc{\frakq}{{\mathfrak q}}
\nc{\frakr}{{\mathfrak r}}
\nc{\fraks}{{\mathfrak s}}
\nc{\frakt}{{\mathfrak t}}
\nc{\fraku}{{\mathfrak u}}
\nc{\frakv}{{\mathfrak v}}
\nc{\frakw}{{\mathfrak w}}
\nc{\frakx}{{\mathfrak x}}
\nc{\fraky}{{\mathfrak y}}
\nc{\frakz}{{\mathfrak z}}
\nc{\frakA}{{\mathfrak A}}
\nc{\frakB}{{\mathfrak B}}
\nc{\frakC}{{\mathfrak C}}
\nc{\frakD}{{\mathfrak D}}
\nc{\frakE}{{\mathfrak E}}
\nc{\frakF}{{\mathfrak F}}
\nc{\frakG}{{\mathfrak G}}
\nc{\frakH}{{\mathfrak H}}
\nc{\frakI}{{\mathfrak I}}
\nc{\frakJ}{{\mathfrak J}}
\nc{\frakK}{{\mathfrak K}}
\nc{\frakL}{{\mathfrak L}}
\nc{\frakM}{{\mathfrak M}}
\nc{\frakN}{{\mathfrak N}}
\nc{\frakO}{{\mathfrak O}}
\nc{\frakP}{{\mathfrak P}}
\nc{\frakQ}{{\mathfrak Q}}
\nc{\frakR}{{\mathfrak R}}
\nc{\frakS}{{\mathfrak S}}
\nc{\frakT}{{\mathfrak T}}
\nc{\frakU}{{\mathfrak U}}
\nc{\frakV}{{\mathfrak V}}
\nc{\frakW}{{\mathfrak W}}
\nc{\frakX}{{\mathfrak X}}
\nc{\frakY}{{\mathfrak Y}}
\nc{\frakZ}{{\mathfrak Z}}
\nc{\bbA}{{\mathbb A}}
\nc{\bbB}{{\mathbb B}}
\nc{\bbC}{{\mathbb C}}
\nc{\bbD}{{\mathbb D}}
\nc{\bbE}{{\mathbb E}}
\nc{\bbF}{{\mathbb F}} \nc{\bbf}{{\mathbf f}}
\nc{\bbG}{{\mathbb G}}
\nc{\bbH}{{\mathbb H}}
\nc{\bbI}{{\mathbb I}}
\nc{\bbJ}{{\mathbb J}}
\nc{\bbK}{{\mathbb K}}
\nc{\bbL}{{\mathbb L}}
\nc{\bbM}{{\mathbb M}}
\nc{\bbN}{{\mathbb N}}
\nc{\bbO}{{\mathbb O}}
\nc{\bbP}{{\mathbb P}}
\nc{\bbQ}{{\mathbb Q}}
\nc{\bbR}{{\mathbb R}}
\nc{\bbS}{{\mathbb S}}
\nc{\bbT}{{\mathbb T}}
\nc{\bbU}{{\mathbb U}}
\nc{\bbV}{{\mathbb V}}
\nc{\bbW}{{\mathbb W}}
\nc{\bbX}{{\mathbb X}}
\nc{\bbY}{{\mathbb Y}}
\nc{\bbZ}{{\mathbb Z}}
\nc{\calA}{{\mathcal A}}
\nc{\calB}{{\mathcal B}}
\nc{\calC}{{\mathcal C}}
\nc{\calD}{{\mathcal D}}
\nc{\calE}{{\mathcal E}}
\nc{\calF}{{\mathcal F}}
\nc{\calG}{{\mathcal G}}
\nc{\calH}{{\mathcal H}}
\nc{\calI}{{\mathcal I}}
\nc{\calJ}{{\mathcal J}}
\nc{\calK}{{\mathcal K}}
\nc{\calL}{{\mathcal L}}
\nc{\calM}{{\mathcal M}}
\nc{\calN}{{\mathcal N}}
\nc{\calO}{{\mathcal O}}
\nc{\calP}{{\mathcal P}}
\nc{\calQ}{{\mathcal Q}}
\nc{\calR}{{\mathcal R}}
\nc{\calS}{{\mathcal S}}
\nc{\calT}{{\mathcal T}}
\nc{\calU}{{\mathcal U}}
\nc{\calV}{{\mathcal V}}
\nc{\calW}{{\mathcal W}}
\nc{\calX}{{\mathcal X}}
\nc{\calY}{{\mathcal Y}}
\nc{\calZ}{{\mathcal Z}}

\nc{\scrA}{{\mathscr A}}
\nc{\scrB}{{\mathscr B}}
\nc{\scrR}{{\mathscr R}}

\nc{\bnu}{{\bar{ \nu}}}

\nc{\olO}{\bar{\calO}}

\nc{\al}{{\alpha}} 
\nc{\be}{{\beta}}
\nc{\ga}{{\gamma}} \nc{\Ga}{{\Gamma}}
 \nc{\hGa}{\widehat{\Gamma}}
\nc{\ve}{{\varepsilon}} 
\nc{\la}{{\lambda}} \nc{\La}{{\Lambda}}
\nc{\om}{\omega} \nc{\Om}{\Omega} 
\nc{\sig}{{\sigma}} \nc{\Sig}{{\Sigma}}

\nc{\tnb}{\psi_{\rm tame}}
\nc{\oM}{\overline{{M}}}
\nc{\op}{{\on{op}}}
\nc{\ad}{{\on{ad}}}
\nc{\alg}{{\on{alg}}}
\nc{\Ad}{{\on{Ad}}}
\nc{\Adm}{{\on{Adm}}} \nc{\aff}{{\on{af}}}
\nc{\Aut}{{\on{Aut}}}
\nc{\Bun}{{\on{Bun}}}
\nc{\cha}{{\on{char}}}
\nc{\der}{{\on{der}}}
\nc{\Der}{{\on{Der}}}
\nc{\diag}{{\on{diag}}}
\nc{\End}{{\on{End}}}
\nc{\Fl}{{\calF\!\ell}}
\nc{\Tr}{{\on{Transp}}}
\nc{\TR}{{\calT\!\calR}}
\nc{\Gal}{{\on{Gal}}}
\nc{\Gr}{{\on{Gr}}}
\nc{\rH}{{\on{H}}}
\nc{\Hom}{{\on{Hom}}}
\nc{\IC}{{\on{IC}}}
\nc{\id}{{\on{id}}}
\nc{\Id}{{\on{Id}}}
\nc{\ind}{{\on{ind}}}
\nc{\Ind}{{\on{Ind}}}
\nc{\Lie}{{\on{Lie}}}
\nc{\Pic}{{\on{Pic}}}
\nc{\pr}{{\on{pr}}}
\nc{\Res}{{\on{Res}}}
\nc{\res}{{\on{res}}} \nc{\Sat}{{\on{Sat}}}
\nc{\s}{{\on{sc}}}
\nc{\drv}{{\on{der}}}
\nc{\sgn}{{\on{sgn}}}
\nc{\Spec}{{\on{Spec}}}\nc{\Spf}{\on{Spf}} 
\nc{\Sph}{\on{Sph}}
\nc{\St}{{\on{St}}}
\nc{\tr}{{\on{tr}}}
\nc{\Mod}{{\mathrm{-Mod}}}
\nc{\Hilb}{{\on{Hilb}}} 
\nc{\Ext}{{\on{Ext}}} 
\nc{\vs}{{\on{Vec}}}
\nc{\ev}{{\on{ev}}}
\nc{\nO}{{\breve{\calO}}}
\nc{\tS}{{\tilde{S}}}
\nc{\spe}{{\on{sp}}}
\nc{\loc}{{\on{loc}}}

\nc{\nscrR}{{\mathscr{R}^{\on{nr}}}}

\nc{\GL}{{\on{GL}}}
\nc{\U}{{\on{U}}}
\nc{\Gl}{\on{Gl}} 
\nc{\GSp}{{\on{GSp}}}
\nc{\gl}{{\frakg\frakl}}
\nc{\SL}{{\on{SL}}} 
\nc{\SU}{{\on{SU}}} 
\nc{\SO}{{\on{SO}}}
\nc{\PGL}{{\on{PGL}}}

\nc{\Conv}{{\on{Conv}}}
\nc{\Rep}{{\on{Rep}}}
\nc{\Dom}{{\on{Dom}}}
\nc{\red}{{\on{red}}}
\nc{\act}{{\on{act}}}
\nc{\nr}{{\on{nr}}}
\nc{\ctf}{{\on{ctf}}}

\nc{\str}{{\on{-}}} 
\nc{\os}{{\bar{s}}}
\nc{\oeta}{{\bar{\eta}}}

\nc{\hookto}{\hookrightarrow}
\nc{\longto}{\longrightarrow}
\nc{\leftto}{\leftarrow}
\nc{\onto}{\twoheadrightarrow}
\nc{\lonto}{\twoheadleftarrow}

\nc{\uG}{{\underline{G}}}
\nc{\uA}{{\underline{A}}}
\nc{\uS}{{\underline{S}}}
\nc{\uT}{{\underline{T}}}
\nc{\uM}{{\underline{M}}}
\nc{\uP}{{\underline{P}}}
\nc{\uB}{{\underline{B}}}
\nc{\uN}{{\underline{N}}}

\nc{\ucG}{{\underline{\calG}}}
\nc{\ucA}{{\underline{\calA}}}
\nc{\ucS}{{\underline{\calS}}}
\nc{\ucT}{{\underline{\calT}}}
\nc{\ucM}{{\underline{\calM}}}
\nc{\ucP}{{\underline{\calP}}}
\nc{\ucN}{{\underline{\calN}}}

\nc{\bF}{{\breve{F}}}

\nc{\oFl}{{\overline{\Fl}}} 
\nc{\bU}{{\overline{U}}}
\nc{\tGr}{{\tilde{\Gr}}}
\nc{\cGr}{\calG\! r}
\nc{\oGr}{\overline{\on{Gr}}} 
\nc{\ocGr}{\overline{\calG\! r}}
\nc{\co}{{\colon}}
\nc{\sch}[1]{(Sch/{#1})}
\nc{\HypLoc}[1]{HypLoc({#1})}

\nc{\ohtimes}{\stackrel{!}{\otimes}}
\nc{\boxtilde}{\widetilde{\boxtimes}}
\nc{\vstar}{{\varhexstar}}

\nc{\Div}{\on{Div}}

\nc{\bslash}{\backslash}
\nc{\algQl}{{\bar{\bbQ}_\ell}}
\nc{\sF}{{\bar{F}}}
\nc{\nF}{{\breve{F}}}
\nc{\nW}{{W^{\on{nr}}}}
\nc{\sk}{{\bar{k}}}
\nc{\cont}{\on{c}}
\nc{\Supp}{\on{Supp}}
\nc{\blt}{\bullet}  
\nc{\dom}{\on{dom}}
\nc{\scon}{{\on{sc}}} 
\nc{\Affine}{\on{Aff}} 
\nc{\nscrA}{\mathscr{A}^{\on{nr}}} 
\nc{\nfraka}{{\bbf^{\on{nr}}}}
\nc{\ran}{{\rangle}}
\nc{\lan}{{\langle}}
\nc{\bk}{{\bar{k}}}
\nc{\tF}{{\tilde{F}}}
\nc{\sS}{{\bar{S}}}
\nc{\LG}{{^\text{L}\hspace{-0.04cm}G}}
\nc{\LL}{{^\text{L}\hspace{-0.07cm}L}}

\nc{\pot}[1]{ [\hspace{-0,5mm}[ {#1} ]\hspace{-0,5mm}] }
\nc{\rpot}[1]{ (\hspace{-0,7mm}( {#1} )\hspace{-0,7mm}) }

\nc{\defined}{\hspace{0.1cm}\stackrel{\text{\tiny \rm def}}{=}\hspace{0.1cm}}

\hypersetup{pdftitle={Optimal ramification bounds for lifting points on general linear and Siegel parahoric local models},pdfauthor={Qihang Li}}

\begin{document}

\title[Optimal ramification bounds for parahoric local models]{Optimal ramification bounds for lifting points on general linear and Siegel parahoric local models}
\author{Qihang Li}
\address{Yau Mathematical Sciences Center, Tsinghua University, Haidian District, Beijing, China}
\email{mathlqh@mail.tsinghua.edu.cn}
\date{}

\maketitle

\begin{abstract}
For the standard minuscule local models of $\mathrm{GL}_n$ and $\mathrm{GSp}_{2g}$, we determine the optimal uniform ramification bound for lifting points of the special fiber at each parahoric level. At Iwahori level, the optimal bound is $\max\{r,n-r\}+1$ for $\mathrm{GL}_n$ with $\mu=(1^r,0^{n-r})$ and $0<r<n$, and $g+1$ in the Siegel case. The latter bound confirms a conjecture in the author's earlier work~\cite{LiUniform}.
\end{abstract}

\setcounter{tocdepth}{1}
\tableofcontents
\setcounter{section}{0}
\thispagestyle{empty}

\section{Introduction}

Let $F$ be the completion of the reflex field of a Shimura variety at a place above a prime $p$. Assume that the level at $p$ is given by a parahoric subgroup in the sense of Bruhat and Tits~\cite{BT84}, and let $\mathcal A$ be an integral model over $\mathcal O_F$, whose generic fiber is identified with the base change of the Shimura variety to $F$. For constructions of such integral models, we refer the reader to~\cite{RZ96} in the PEL case and to~\cite{KP18,KPZ24} for Shimura varieties of abelian type. In this paper, we return to the lifting problem raised in~\cite{LiUniform}. Given a closed point $x$ of the special fiber of $\mathcal A$, how much ramification is needed to lift $x$ to characteristic zero without extending its residue field?

More precisely, let $k$ be a finite extension of the residue field of $\mathcal O_F$ and let $R$ be a complete discrete valuation ring (DVR) extending $\mathcal O_F$ with residue field $k$. We ask whether a given $x\in\mathcal A(k)$ lifts to an $R$-point of $\mathcal A$. If $\mathcal A$ is smooth at $x$, Hensel's lemma gives such a lift even when $R$ is unramified over $\mathcal O_F$. At a singular point of the special fiber the answer can depend on the ramification index $e(R/\mathcal O_F)$.

Suppose that we have a local model diagram
$$
\mathcal A \xleftarrow{\,f\,} \widetilde{\mathcal A} \xrightarrow{\,h\,} \mathcal M,
$$
where $f$ is a torsor under a smooth affine group scheme with geometrically connected special fiber and $h$ is smooth. For the existence of such local model diagrams in various cases, we refer the reader to~\cite{Hai05,RZ96,KP18,KPZ24}. By Lang's theorem we may choose $\widetilde x\in\widetilde{\mathcal A}(k)$ above $x$. Then $x$ lifts over $R$ if and only if $h(\widetilde x)$ does. Indeed, given a lift of $x$, smoothness of $f$ and Hensel's lemma give a lift of $\widetilde x$ above it. Applying $h$ gives a lift of $h(\widetilde x)$. Conversely, given a lift of $h(\widetilde x)$, smoothness of $h$ and Hensel's lemma give a lift of $\widetilde x$ above it, whose image under $f$ is a lift of $x$. In particular, any sufficient ramification bound for $\mathcal M$ also applies to $\mathcal A$~\cite[Lemma~2.1]{LiUniform}.

We call a positive integer $N$ a \textit{uniform ramification bound} for $\mathcal M$ if, for every $k$ and $R$ as above,
$$
e(R/\mathcal O_F)\geq N
\quad\Longrightarrow\quad
\mathcal M(R)\longrightarrow\mathcal M(k)\ \text{is surjective}.
$$
We denote the least such integer, when it exists, by $N(\mathcal M)$. In~\cite[Theorem~1.2]{LiUniform}, the author proved the existence of $N(\mathcal M)$ for every generalized Pappas--Zhu local model attached to a split connected reductive group over a finite extension $F$ of $\mathbb Q_p$. Of the three methods developed there, the one based on curves in the special fiber applies in this generality but does not yield an explicit bound.

The other two methods, based on strands and Grassmann necklaces, yield explicit upper bounds for the standard minuscule local models of $\mathrm{GL}_n$ and the Siegel local models of $\mathrm{GSp}_{2g}$ over $\mathbb Z_p$. The corresponding cocharacters are $(1^r,0^{n-r})$ and $(1^g,0^g)$, respectively.

In both cases, the resulting upper bounds hold at every parahoric level. At Iwahori level, the author also obtained lower bounds for $N(\mathcal M)$ by comparing the valuations of the Pl\"ucker coordinates of an arbitrary lift of a suitably chosen $\mathbb F_p$-point. We summarize these results from~\cite[Theorem~1.2, Remark~4.7 and \S4.2]{LiUniform} in the following table. In the first row, put $m=\min\{r,n-r\}$ and write $n+m-1=qm+u$ with $0\leq u<m$.
$$
\begin{array}{c|cc|c}
 & \multicolumn{2}{c|}{\text{Upper bounds at all parahoric levels}} & \text{Lower bound}\\
 & \text{Strands} & \text{Grassmann necklaces} & \text{at Iwahori level}\\ \hline
 \mathrm{GL}_n,\quad 0<r<n & q^{m-u}(q+1)^u & n & \max\{r,n-r\}+1\\
 \mathrm{GSp}_{2g},\quad g\geq1 & 2\cdot 3^{g-1} & 2g & g+1
\end{array}
$$
For $\mathrm{GL}_n$ with $r=1$ or $r=n-1$, the upper bound obtained by the Grassmann necklace method coincides with the lower bound, giving $N(\mathcal M)=n$ at Iwahori level. In the Siegel case, the author proved that the lower bound is optimal for $g=1,2$ and conjectured that it is optimal in every genus~\cite[Remark~4.11 and Conjecture~4.12]{LiUniform}.

In this paper, we determine the exact value of $N(\mathcal M)$ for both families at every parahoric level. In the Iwahori case, we show that the lower bounds in the last column of the table are also sufficient, thereby confirming the conjecture in the Siegel case.

Throughout the remainder of the paper, $\mathcal O$ denotes a complete DVR extending $\mathbb Z_p$, with fraction field $K$, finite residue field $k$, and uniformizer $\pi$. We write $e=v_\pi(p)$ for its ramification index over $\mathbb Z_p$, where $v_\pi(\pi)=1$ and $v_\pi(0)=+\infty$. We first state our main result at Iwahori level.

\begin{thm}[Iwahori level]\label{main_thm}
Let $\mathcal M$ be one of the following Iwahori local models over $\mathbb Z_p$. Then
$$
N(\mathcal M)=
\begin{cases}
\max\{r,n-r\}+1 & \text{for }\mathrm{GL}_n,\quad \mu=(1^r,0^{n-r}),\quad 0<r<n,\\
g+1 & \text{for }\mathrm{GSp}_{2g},\quad \mu=(1^g,0^g),\quad g\geq1.
\end{cases}
$$
Moreover, for every $\mathcal O$ as above, the reduction map
$$
\mathcal M(\mathcal O)\longrightarrow\mathcal M(k)
$$
is surjective if and only if $e\geq N(\mathcal M)$.

For $\mathrm{GL}_n$ with $r=0$ or $r=n$, the unique point of the special fiber lifts over every $\mathcal O$, so that $N(\mathcal M)=1$.
\end{thm}

The general linear and Siegel cases are proved in Theorems~\ref{GLn_Iwahori_thm} and~\ref{Siegel_Iwahori_thm}, respectively. In each nontrivial case, we exhibit a single $\mathbb F_p$-point that admits no lift over any $\mathcal O$ with $e<N(\mathcal M)$.

The Iwahori bounds remain sufficient at every parahoric level, although they need not be optimal for a fixed parahoric level. In fact, we determine the optimal bound at each parahoric level. Let $I$ be the set of vertices in the closure of the corresponding facet in the reduced Bruhat--Tits building, and denote the associated local model by $\mathcal M_I$.

For $\mathrm{GL}_n$ with $0<r<n$, Theorem~\ref{GLn_parahoric_thm} gives
$$
N(\mathcal M_I)=\min\{|I|,\max\{r,n-r\}+1\}.
$$

For $\mathrm{GSp}_{2g}$, Theorem~\ref{Siegel_parahoric_thm} gives
$$
N(\mathcal M_I)=
\begin{cases}
|I|, & \text{if $I$ contains a hyperspecial vertex},\\
|I|+1, & \text{otherwise}.
\end{cases}
$$
In both cases, the reduction map is surjective if and only if $e\geq N(\mathcal M_I)$.

We revisit the example of modular curves discussed in~\cite[Example~1.1]{LiUniform} to illustrate how ramification enters the lifting problem and how the optimal bound can be determined explicitly.

\begin{ex}[Isogenies of elliptic curves]\label{ex_intro_elliptic}

Consider the Shimura datum $(\mathrm{GL}_2,\mathfrak H^\pm)$, where $\mathfrak H^\pm$ denotes the union of the upper and lower half-planes. At Iwahori level at $p$ and sufficiently small prime-to-$p$ level, the integral model $\mathcal A$ over $\mathbb Z_p$ parametrizes isogenies of elliptic curves
$$
E_1 \xrightarrow{\,f\,} E_2
$$
of degree $p$, together with the prescribed prime-to-$p$ level structure, which we omit from the notation. At a singular closed point of the special fiber with residue field $k$, we have $\ker f\simeq\alpha_p$. By the Oort--Tate classification~\cite{OT}, a lift of $\ker f$ over $W(k)$ would give two elements of $pW(k)$ whose product is $p$ times a unit, which is impossible. This obstruction has a particularly simple interpretation in terms of the associated local model.

Let $\mathcal M$ be the Iwahori local model for $\mathrm{GL}_2$ with $\mu=(1,0)$. Its special fiber has a unique singular point, which corresponds to the origin in the affine chart
$$
U\simeq\Spec\bigl(\mathbb Z_p[x,y]/(xy-p)\bigr)
$$
of $\mathcal M$~\cite[\S2.1]{PRS}. Any lift of this point over $\mathbb Z_p$ would necessarily factor through $U$, giving a pair $(a,b)\in\mathbb Z_p^2$ such that
$$
a\equiv b\equiv 0\pmod p,\qquad ab=p.
$$
This is impossible, since the first condition implies that $ab$ is divisible by $p^2$.

To understand how ramification resolves this obstruction, let us recall the moduli interpretation of $\mathcal M$. For a $\mathbb Z_p$-algebra $R$, we identify each term of the lattice chain, after base change to $R$, with
$$
V_R=Rv_1\oplus Rv_2
$$
using its standard basis. Under these identifications, the transition maps are given by
$$
\alpha=\operatorname{diag}(p,1),\qquad
\beta=\operatorname{diag}(1,p).
$$
An $R$-point of $\mathcal M$ is a pair $(W_0,W_1)$ of rank-one locally direct summands of $V_R$ satisfying the compatibility conditions
$$
\alpha(W_0)\subset W_1,\qquad \beta(W_1)\subset W_0.
$$
Equivalently, we require the following diagram to commute.
$$
\begin{array}{ccccc}
V_R & \xrightarrow{\alpha} & V_R & \xrightarrow{\beta} & V_R\\
\cup && \cup && \cup\\
W_0 & \longrightarrow & W_1 & \longrightarrow & W_0.
\end{array}
$$
The repetition of $W_0$ reflects the periodicity of the lattice chain, and the composite $\beta\circ\alpha$ is multiplication by $p$.

On the affine chart where the two submodules are of the form
$$
W_0=R(v_1+xv_2),\qquad W_1=R(yv_1+v_2),
$$
the compatibility conditions reduce to the single equation $xy=p$, recovering the affine chart $U$ above. Its origin in the special fiber corresponds to the pair
$$
(W_0,W_1)=(\mathbb F_pv_1,\mathbb F_pv_2).
$$

Let us first consider the smooth point $(\mathbb F_pv_1,\mathbb F_pv_1)$. The corresponding diagram is
$$
\begin{array}{ccccc}
V_{\mathbb F_p} & \xrightarrow{\operatorname{diag}(0,1)} & V_{\mathbb F_p} & \xrightarrow{\operatorname{diag}(1,0)} & V_{\mathbb F_p}\\
\cup && \cup && \cup\\
\mathbb F_pv_1 & \xrightarrow{0} & \mathbb F_pv_1 & \xrightarrow{\mathrm{id}} & \mathbb F_pv_1.
\end{array}
$$
In this case, simply lifting each coordinate line to the corresponding coordinate line over $\mathbb Z_p$ gives a lift
$$
\begin{array}{ccccc}
V_{\mathbb Z_p} & \xrightarrow{\alpha} & V_{\mathbb Z_p} & \xrightarrow{\beta} & V_{\mathbb Z_p}\\
\cup && \cup && \cup\\
\mathbb Z_pv_1 & \xrightarrow{p} & \mathbb Z_pv_1 & \xrightarrow{\mathrm{id}} & \mathbb Z_pv_1.
\end{array}
$$
The same procedure gives a lift of the smooth point $(\mathbb F_pv_2,\mathbb F_pv_2)$.

For the singular point $(\mathbb F_pv_1,\mathbb F_pv_2)$, this procedure fails. Indeed, the pair $(\mathbb Z_pv_1,\mathbb Z_pv_2)$ violates the first compatibility condition, since
$$
\alpha(\mathbb Z_pv_1)=p\mathbb Z_pv_1\not\subset\mathbb Z_pv_2.
$$
Passing to the totally ramified quadratic extension $\mathcal O=\mathbb Z_p[\pi]$ with $\pi^2=p$, we can modify the two coordinate lines by setting
$$
\widetilde W_0=\mathcal O(v_1+\pi v_2),\qquad
\widetilde W_1=\mathcal O(v_2+\pi v_1).
$$
These modifications preserve the prescribed reductions modulo $\pi$. Furthermore, the identities
$$
\begin{aligned}
\alpha(v_1+\pi v_2)&=pv_1+\pi v_2=\pi(v_2+\pi v_1),\\
\beta(v_2+\pi v_1)&=pv_2+\pi v_1=\pi(v_1+\pi v_2)
\end{aligned}
$$
show that both compatibility conditions are satisfied. We have thus obtained a lift of the singular point over $\mathcal O$.

The three points considered above form a complete set of representatives for the Iwahori orbits in the special fiber. This example illustrates the basic idea behind our construction of lifts. By allowing ramification, we gain the freedom to modify the generators of the coordinate subspaces by terms of positive valuation so as to satisfy the compatibility conditions without changing their reductions.

It remains to determine the optimal uniform ramification bound. Let $\mathcal O$ now be an arbitrary complete DVR as above. The equation of the affine chart $U$ shows that the singular point lifts over $\mathcal O$ if and only if $p$ can be written as a product of two elements of $\pi\mathcal O$. Clearly, this is equivalent to $e\geq2$. Indeed, if $e\geq2$, the factorization $p=\pi\cdot(p/\pi)$ gives the explicit lift
$$
\widetilde W_0=\mathcal O(v_1+\pi v_2),\qquad
\widetilde W_1=\mathcal O\bigl(v_2+(p/\pi)v_1\bigr),
$$
which recovers the preceding construction when $\pi^2=p$.

Since all other points of the special fiber lift by smoothness, we conclude that $N(\mathcal M)=2$. This agrees with Theorem~\ref{main_thm} for $n=2$ and $r=1$, or equivalently for $g=1$. Momose and Shimura~\cite[Main Theorem]{MoSh} obtained lower bounds on the ramification index for elliptic curves with supersingular reduction equipped with a cyclic subgroup of order $p^r$. For $r=1$, their result gives the same necessary condition $e\geq2$.
\end{ex}

\subsection{Strategy of the proof}

Our proof builds on the strand method developed in~\cite{LiUniform}. As recalled in \S\ref{lattice_section}, it suffices to lift the standard coordinate representatives in the special fiber. In \S\ref{strand_section}, we review the strand decomposition, which allows us to reduce the lifting problem to individual strands in the general linear case, and to self-dual strands and pairs of distinct dual strands in the Siegel case.

The main innovation lies in the construction of a lift of an individual strand. Consider a nontrivial strand of rank $r$ with support $\{1,\ldots,n\}$. We decompose it into paths by removing the arrows connecting the two subsets $\{1,\ldots,r\}$ and $\{r+1,\ldots,n\}$. In \S\ref{path_section}, we develop the two main ingredients of our construction. To each path we associate a subspace and a linear functional, which together control the prescribed coordinates along the lattice chain. We then construct a matrix that allows us to join these paths while controlling the ramification required for the resulting lift.

We apply these constructions in \S\ref{GLn_optimal_bound} and \S\ref{Siegel_optimal_bound} to establish the desired bounds for $\mathrm{GL}_n$ and $\mathrm{GSp}_{2g}$, respectively. In the Siegel case, the self-duality of a strand allows us to choose the matrix in Lemma~\ref{matrix_lem} to be symmetric, ensuring that the resulting subspace is Lagrangian.

At parahoric level, several coordinates may be replaced simultaneously, so the strand decomposition need not be unique. In \S\ref{GLn_parahoric} and \S\ref{Siegel_parahoric}, we exploit this flexibility by means of a directed graph to construct strands of bounded length, compatibly with duality in the Siegel case. This allows us to apply the lifting results at Iwahori level to obtain sharper bounds for individual parahoric levels.

Finally, following the approach of~\cite{LiUniform}, we establish the optimality of these bounds by comparing valuations of Pl\"ucker coordinates of arbitrary lifts of suitable $\mathbb F_p$-points using Proposition~\ref{prop_minors}.

\subsection{Acknowledgements}

This paper is a sequel to~\cite{LiUniform}. The lifting problem studied in both papers arose during discussions of the counting points formula in~\cite{Deeper@HLS}. The author is grateful to Thomas J.~Haines and Beno\^it Stroh for posing the question and for many valuable discussions in the course of their joint work.

\subsection{Outline}

In \S\ref{lattice_section}, we recall the moduli interpretation of the standard minuscule local models for $\mathrm{GL}_n$ and the Siegel local models for $\mathrm{GSp}_{2g}$. We also recall the description of lifts in terms of lattice intersections and the reduction of the lifting problem to standard coordinate representatives.

In \S\ref{strand_section}, we review the notion of strands introduced in~\cite{LiUniform} and the duality of strands in the Siegel case.

In \S\ref{path_section}, we establish two lemmas used in the construction of lifts for both families. The first associates a subspace and a linear functional with each directed path. The second constructs a matrix with prescribed properties that allows us to join the paths arising from a strand.

In \S\ref{GLn_optimal_bound}, we determine the optimal uniform ramification bound for $\mathrm{GL}_n$. We first treat the Iwahori case and then extend the construction to arbitrary parahoric levels.

Finally, in \S\ref{Siegel_optimal_bound}, we adapt the construction to produce Lagrangian subspaces and determine the optimal uniform ramification bound for $\mathrm{GSp}_{2g}$ at each parahoric level. In particular, we show how the optimal bound depends on whether the closure of the corresponding facet contains a hyperspecial vertex.

\subsection{AI Usage}

The author used a large language model (LLM) to improve the exposition throughout the manuscript, to help identify relevant literature, and to assist in drafting and verifying parts of the proofs. The LLM also generated many of the tables and diagrams in this paper, including those depicting strands as directed cycles with their initial indices circled. The author takes full responsibility for the entire content of this paper.

\section{Lattices and coordinate representatives}\label{lattice_section}

In this section, we recall the moduli interpretation of the minuscule Iwahori local models for $\mathrm{GL}_n$ and $\mathrm{GSp}_{2g}$ and collect several lemmas that will be used in the sequel. We follow the notation of~\cite{LiUniform}, where the proofs of these lemmas can also be found.

We first describe the ambient lattice chain for $\mathrm{GL}_n$. Let
$$
\Lambda:=\mathbb Z_pv_1\oplus\cdots\oplus\mathbb Z_pv_n,
$$
where $v_1,\ldots,v_n$ is a chosen basis. For $0\leq i\leq n$, let $\Lambda_i$ be a copy of $\Lambda$ equipped with the corresponding basis. We identify $\Lambda_n$ with $\Lambda_0$ via these bases. For $1\leq i\leq n$, define the transition map $\alpha_{i-1}\colon\Lambda_{i-1}\to\Lambda_i$ by
$$
\alpha_{i-1}(v_j)=
\begin{cases}
pv_j,& j=i,\\
v_j,& j\neq i.
\end{cases}
$$
Thus we obtain a periodic lattice chain
$$
\Lambda_0\xrightarrow{\alpha_0}\Lambda_1\xrightarrow{\alpha_1}\cdots\xrightarrow{\alpha_{n-2}}\Lambda_{n-1}\xrightarrow{\alpha_{n-1}}\Lambda_n=\Lambda_0,
$$
with $\alpha_{n-1}\circ\cdots\circ\alpha_0=p\,\mathrm{id}_{\Lambda_0}$. Here and below, tensor products of these lattices are taken over $\mathbb Z_p$.

\begin{dfn}\label{local_model_gln_def}
Let $0\leq r\leq n$. The standard Iwahori local model $\mathcal M$ for $\mathrm{GL}_n$ associated with the cocharacter $\mu=(1^r,0^{n-r})$ is the scheme over $\Spec(\mathbb Z_p)$ whose $R$-points, for a $\mathbb Z_p$-algebra $R$, are tuples $(W_0,\ldots,W_n)$, where each $W_i\subset\Lambda_i\otimes R$ is a locally direct summand of rank $r$, satisfying
$$
(\alpha_{i-1}\otimes 1)(W_{i-1})\subset W_i\qquad(1\leq i\leq n),
\qquad W_n=W_0.
$$
Equivalently, these submodules fit into a commutative diagram
$$
\xymatrix@C=4em{
\Lambda_0\otimes R \ar[r]^{\alpha_0\otimes 1}
& \Lambda_1\otimes R \ar[r]
& \cdots \ar[r]
& \Lambda_{n-1}\otimes R \ar[r]^{\alpha_{n-1}\otimes 1}
& \Lambda_n\otimes R \\
W_0 \ar[u] \ar[r]
& W_1 \ar[u] \ar[r]
& \cdots \ar[r]
& W_{n-1} \ar[u] \ar[r]
& W_n=W_0 \ar[u]
}
$$
in which the vertical arrows are the natural inclusions and the bottom horizontal arrows are induced by the transition maps $\alpha_{i-1}\otimes 1$.
\end{dfn}

For this description of the local model, see~\cite[Definition~2]{Deg@HainesNgo} and~\cite[Proposition~7.2 and the following paragraph]{PZ}. We adopt the convention that the submodules $W_i$ have rank $r$, whereas in~\cite{Deg@HainesNgo} and~\cite[\S2.1]{PRS} the quotients have rank $r$ for the same cocharacter. The two conventions are related by duality, as explained in~\cite[Lemma~4.8]{Go}.

For the purpose of constructing lifts, it is convenient to regard all the lattices $\Lambda_i$ as submodules of $\Lambda_n\otimes\mathbb Q_p$. More precisely, for $0\leq i\leq n$, we identify $\Lambda_i$ with its image under the composite $\alpha_{n-1}\circ\cdots\circ\alpha_i$, with the convention that the empty composite is the identity. Under these identifications, we have
$$
\Lambda_i=\bigoplus_{1\leq j\leq i}\mathbb Z_pv_j
\oplus\bigoplus_{i<j\leq n}\mathbb Z_ppv_j,
$$
and the transition maps become the natural inclusions
$$
p\Lambda_n=\Lambda_0\subset\Lambda_1\subset\cdots\subset\Lambda_{n-1}\subset\Lambda_n.
$$

After extending scalars to $\mathcal O$, we regard each $\Lambda_i\otimes\mathcal O$ as a lattice in $\Lambda_n\otimes K$. Throughout the paper, the $j$-th coordinate vector of $\Lambda_i\otimes k$ refers to the reduction of $v_j$ if $j\leq i$ and of $pv_j$ if $j>i$, with respect to the above identification.

With the above identifications, we can reformulate the lifting problem in terms of a single subspace over the fraction field $K$.

\begin{lem}\label{GLn_subspace_version_lifting}
Let $x=(W_0,\ldots,W_n)\in\mathcal M(k)$. Constructing a lift of $x$ to $\mathcal O$ is equivalent to finding an $r$-dimensional $K$-subspace
$$
W\subset\Lambda_n\otimes K
$$
such that, for every $0\leq i\leq n$, the image of
$$
W\cap(\Lambda_i\otimes\mathcal O)
$$
under the natural reduction map $\Lambda_i\otimes\mathcal O\to\Lambda_i\otimes k$ is precisely $W_i$.
\end{lem}

\begin{proof}
See~\cite[Lemma~3.9]{LiUniform}.
\end{proof}

We now turn to the Siegel case. Let $n=2g$ and $r=g$. For $1\leq j\leq 2g$, write $j^*=2g+1-j$. Equip $\Lambda_{2g}\otimes\mathbb Q_p$ with the standard symplectic form
$$
\langle x,y\rangle=\sum_{j=1}^{g}(x_jy_{j^*}-x_{j^*}y_j).
$$
Under the above identifications, the form $p^{-1}\langle\ ,\ \rangle$ induces a perfect pairing
$$
\Lambda_i\times\Lambda_{2g-i}\longrightarrow\mathbb Z_p
$$
for every $0\leq i\leq 2g$. With respect to the chosen bases of $\Lambda_i$ and $\Lambda_{2g-i}$, this pairing is given by the same formula as above.

\begin{dfn}\label{local_model_GSp_def}
The standard Iwahori local model $\mathcal M$ for $\mathrm{GSp}_{2g}$ associated with the cocharacter $\mu=(1^g,0^g)$ is the closed subscheme of the local model for $\mathrm{GL}_{2g}$ in Definition~\ref{local_model_gln_def} defined by the additional condition
$$
W_{2g-i}=W_i^\perp\qquad(0\leq i\leq 2g).
$$
Here, for a $\mathbb Z_p$-algebra $R$, the orthogonal complement of $W_i$ is taken in $\Lambda_{2g-i}\otimes R$ with respect to the base change of the above perfect pairing to $R$.
\end{dfn}

For this description of the Siegel local model, see~\cite[Definition~7]{Deg@HainesNgo}, \cite[\S2.2]{PRS} and~\cite[Proposition~7.3 and the following paragraph]{PZ}.

In the Siegel case, we have the following analogue of Lemma~\ref{GLn_subspace_version_lifting}.

\begin{lem}\label{GSp_subspace_version_lifting}
Let $x=(W_0,\ldots,W_{2g})\in\mathcal M(k)$. Constructing a lift of $x$ to $\mathcal O$ is equivalent to finding a Lagrangian $K$-subspace
$$
W\subset\Lambda_{2g}\otimes K
$$
such that, for every $0\leq i\leq 2g$, the image of
$$
W\cap(\Lambda_i\otimes\mathcal O)
$$
under the natural reduction map $\Lambda_i\otimes\mathcal O\to\Lambda_i\otimes k$ is precisely $W_i$. Moreover, it suffices to verify this condition for $0\leq i\leq g$.
\end{lem}

\begin{proof}
For the first assertion, see~\cite[Lemma~3.24]{LiUniform}. For the last assertion, recall that $\Lambda_i\otimes\mathcal O$ and $\Lambda_{2g-i}\otimes\mathcal O$ are perfectly paired under $p^{-1}\langle\ ,\ \rangle$. Since $W$ is Lagrangian and $W\cap(\Lambda_i\otimes\mathcal O)$ spans $W$ over $K$, we have
$$
\bigl(W\cap(\Lambda_i\otimes\mathcal O)\bigr)^\perp
=W\cap(\Lambda_{2g-i}\otimes\mathcal O).
$$
As $W\cap(\Lambda_i\otimes\mathcal O)$ is a direct summand of $\Lambda_i\otimes\mathcal O$, taking its orthogonal complement commutes with reduction modulo $\pi$. Thus, if $W\cap(\Lambda_i\otimes\mathcal O)$ reduces to $W_i$, then $W\cap(\Lambda_{2g-i}\otimes\mathcal O)$ necessarily reduces to $W_i^\perp=W_{2g-i}$.
\end{proof}

We now recall a further reduction of the lifting problem that applies to both local models considered above. Each Iwahori orbit in the special fiber contains a standard $\mathbb F_p$-rational representative indexed by an element of the extended affine Weyl group (see~\cite[\S3.2 and \S3.10]{dCHL18}). In terms of the moduli descriptions above, these representatives are precisely the tuples $(W_0,\ldots,W_n)$ in which each $W_i$ is spanned by a subset of the standard basis of $\Lambda_i\otimes k$. We refer to them as \textit{standard coordinate representatives}.

\begin{lem}\label{orbit_one_point}
For either of the two Iwahori local models considered above, the reduction map
$$
\mathcal M(\mathcal O)\longrightarrow\mathcal M(k)
$$
is surjective if every standard coordinate representative admits a lift to $\mathcal O$.
\end{lem}

\begin{proof}
See~\cite[Lemma~2.2]{LiUniform}.
\end{proof}

\section{Strands and duality}\label{strand_section}

By Lemma~\ref{orbit_one_point}, it suffices to construct lifts of the standard coordinate representatives. In this section, we recall from~\cite{LiUniform} how to associate a collection of strands to each such representative and how the self-duality condition in the Siegel case induces a duality on these strands.

\subsection{Coordinate sequences for $\mathrm{GL}_n$}\label{gl_n_strand_section}

Let $x=(W_0,\ldots,W_n)\in\mathcal M(k)$ be a standard coordinate representative. For each $0\leq i\leq n$, let $S_i\subset\{1,\ldots,n\}$ be the set of indices of the standard basis vectors of $\Lambda_i\otimes k$ spanning $W_i$. Since $\alpha_{i-1}\otimes 1$ sends the $i$-th basis vector to zero and every other basis vector to the corresponding basis vector of $\Lambda_i\otimes k$, it follows from Definition~\ref{local_model_gln_def} that the standard coordinate representatives are in bijection with sequences $(S_0,\ldots,S_n)$ satisfying
$$
|S_i|=r,\qquad S_n=S_0,\qquad S_{i-1}\setminus\{i\}\subset S_i
\quad(1\leq i\leq n).
$$

In particular, whenever $S_i\neq S_{i-1}$, the set $S_i$ is obtained from $S_{i-1}$ by replacing $i$ with a unique index $j\notin S_{i-1}$. We record this replacement by an arrow $i\to j$. Since $S_n=S_0$ and each index can be removed only at its own step, these arrows form a disjoint union of directed cycles. Moreover, if $j<i$, then $j$ remains in $S_n=S_0$, whereas if $j>i$, then $j$ cannot belong to $S_0$. This motivates the following definition.

\begin{dfn}\label{strand_defnition}
A \textit{strand} $\mathcal S$ is a directed cycle on a subset of $\{1,\ldots,n\}$ with distinct vertices, considered up to cyclic rotation. If $\mathcal S$ has at least two vertices, we define its set of \textit{initial indices} by
$$
I(\mathcal S)=\{b\mid a\to b\text{ is an arrow of }\mathcal S\text{ with }a>b\}.
$$
For a singleton strand $a\to a$, we set $I(\mathcal S)=\{a\}$. The \textit{rank} of $\mathcal S$ is defined to be $|I(\mathcal S)|$ and the \textit{support} of a strand $\mathcal S$ is the set of its vertex labels.
\end{dfn}

The directed cycles arising from the coordinate replacements described above give rise to nontrivial strands. For each index $j$ that belongs to every $S_i$, we associate a singleton strand $j\to j$. In this way, the entire coordinate sequence can be encoded by a collection of strands.

\begin{lem}\label{strand_sequence_same}
The above construction gives a bijection between coordinate sequences of rank $r$ and collections of strands with pairwise disjoint supports and total rank $r$. The initial indices of each strand are precisely the elements of $S_0$ belonging to its support. An index outside the support of every strand belongs to none of the sets $S_i$.
\end{lem}

\begin{proof}
See~\cite[Lemma~3.6]{LiUniform}. We briefly recall how to recover the coordinate sequence from a given collection of strands. First, take $S_0$ to be the union of the sets of initial indices of all strands. Then, proceeding in increasing order from $i=1$ to $i=n$, set
$$
S_i=
\begin{cases}
(S_{i-1}\setminus\{i\})\cup\{j\}, & \text{if }i\to j\text{ is an arrow of a strand},\\
S_{i-1}, & \text{if }i\text{ belongs to no strand}.
\end{cases}
$$
In particular, a singleton strand contributes the same index to every $S_i$.
\end{proof}

The advantage of this description is that we can solve the lifting problem for each strand separately. Indeed, let $\mathcal S$ be a nontrivial strand of rank $r_{\mathcal S}$ with $s$ vertices, whose labels in increasing order are $j_1<\cdots<j_s$. By definition, $\mathcal S$ has exactly $r_{\mathcal S}$ descending arrows and $s-r_{\mathcal S}$ ascending arrows. Since each replacement takes place within the support of a single strand, we have
$$
|S_i\cap\{j_1,\ldots,j_s\}|=r_{\mathcal S}\qquad(0\leq i\leq n).
$$
Restricting the lattice chain to the coordinate subspace
$$
Kv_{j_1}\oplus\cdots\oplus Kv_{j_s}
$$
and relabeling $j_1,\ldots,j_s$ as $1,\ldots,s$, respectively, gives the standard lattice chain for $\mathrm{GL}_s$ after omitting the repeated lattices arising from steps outside the support of $\mathcal S$.

Since the supports of distinct strands are disjoint, each lattice $\Lambda_i\otimes\mathcal O$ decomposes as a direct sum according to these supports and the remaining coordinates. Consequently, taking the direct sum of the lifts constructed for the individual strands gives a lift of the original coordinate sequence by Lemma~\ref{GLn_subspace_version_lifting}. A singleton strand $j\to j$ admits the lift $Kv_j$, while an index belonging to no strand contributes the zero subspace. In particular, the cases $r=0$ and $r=n$ admit lifts over every $\mathcal O$.

\subsection{Dual strands in the Siegel model}

Let $x=(W_0,\ldots,W_{2g})\in\mathcal M(k)$ be a standard coordinate representative in the Siegel case. As in \S\ref{gl_n_strand_section}, we associate with $x$ a coordinate sequence $(S_0,\ldots,S_{2g})$ and hence a collection of strands with pairwise disjoint supports. We now recall the additional symmetries imposed by the self-duality condition in Definition~\ref{local_model_GSp_def}.

Recall that $j^*=2g+1-j$. For a subset $A\subset\{1,\ldots,2g\}$, put
$$
A^*=\{j^*\mid j\in A\}.
$$
The self-duality condition $W_{2g-i}=W_i^\perp$ translates into
\refstepcounter{equation}\label{GSp_coordinate_duality}
$$
S_{2g-i}=\{1,\ldots,2g\}\setminus S_i^*\qquad(0\leq i\leq 2g).
\leqno\textup{(\theequation)}
$$
In particular, since $S_{2g}=S_0$, we have
$$
j^*\in S_0\quad\Longleftrightarrow\quad j\notin S_0.
$$
Moreover, if $a\to b$ is a replacement arrow with $a\neq b$, applying~\eqref{GSp_coordinate_duality} at $i=a-1$ and $i=a$ gives
$$
S_{a^*}=(S_{a^*-1}\setminus\{a^*\})\cup\{b^*\}.
$$
Thus $a^*\to b^*$ is also a replacement arrow. These observations lead to the following definition.

\begin{dfn}\label{dual_operations}
Let $\mathcal S$ be a nontrivial strand. Its \textit{dual strand} $\mathcal S^*$ is obtained by replacing each vertex $j$ by $j^*$ and each arrow $a\to b$ by $a^*\to b^*$. An index $j^*$ is an initial index of $\mathcal S^*$ if and only if $j$ is a non-initial index of $\mathcal S$.

We say that $\mathcal S$ is \textit{self-dual} if $\mathcal S^*=\mathcal S$, where equality is understood up to cyclic rotation, including the initial indices.
\end{dfn}

Since the involution $j\mapsto j^*$ reverses the order of the indices, it interchanges ascending and descending arrows. In particular, if $\mathcal S$ has $s$ vertices and rank $r_{\mathcal S}$, then $\mathcal S^*$ has $s$ vertices and rank $s-r_{\mathcal S}$. A self-dual strand of rank $r_{\mathcal S}$ therefore has exactly $2r_{\mathcal S}$ vertices.

\begin{lem}\label{classify_strands}
The nontrivial strands associated with a standard coordinate representative in the Siegel case are partitioned into self-dual strands and pairs $\mathcal S,\mathcal S^*$ of distinct dual strands. In the latter case, $\mathcal S$ and $\mathcal S^*$ have disjoint supports.
\end{lem}

\begin{proof}
See~\cite[Lemma~3.22]{LiUniform}.
\end{proof}

Singleton strands are treated separately. If $j$ forms a singleton strand, then $j\in S_i$ for every $i$. By~\eqref{GSp_coordinate_duality}, we have $j^*\notin S_i$ for every $i$, so $j^*$ does not occur in any strand. On the corresponding coordinate plane $Kv_j\oplus Kv_{j^*}$, the required Lagrangian lift is simply $Kv_j$.

For a pair of distinct dual strands, it suffices to solve the lifting problem for one of them in the general linear case. The lift of the other strand is then determined by the symplectic pairing.

\begin{lem}\label{paired_strand_lift}
Let $\mathcal S,\mathcal S^*$ be a pair of distinct dual strands with disjoint supports, and let $V_1$ and $V_2$ be the coordinate subspaces spanned by the vertices of $\mathcal S$ and $\mathcal S^*$, respectively. Suppose that $W'\subset V_1$ is a $K$-subspace whose lattice intersections recover the coordinate sequence associated with $\mathcal S$. Put
$$
W''=\{y\in V_2\mid\langle x,y\rangle=0\text{ for every }x\in W'\}.
$$
Then $W''$ recovers the coordinate sequence associated with $\mathcal S^*$, and $W'\oplus W''$ is a Lagrangian subspace of $V_1\oplus V_2$.
\end{lem}

\begin{proof}
See~\cite[proof of Theorem~3.25]{LiUniform}. We briefly recall the argument. Both $V_1$ and $V_2$ are isotropic, and the symplectic form induces a perfect pairing between them. Thus $W'\oplus W''$ is Lagrangian in $V_1\oplus V_2$. Moreover, the perfect pairing between $\Lambda_i\otimes\mathcal O$ and $\Lambda_{2g-i}\otimes\mathcal O$ restricts to a perfect pairing between the corresponding lattices in $V_1$ and $V_2$. By the same argument as in the proof of Lemma~\ref{GSp_subspace_version_lifting}, the reduction of $W''\cap(\Lambda_i\otimes\mathcal O)$ is the annihilator of the reduction of $W'\cap(\Lambda_{2g-i}\otimes\mathcal O)$ with respect to this restricted pairing. The assertion now follows from~\eqref{GSp_coordinate_duality}.
\end{proof}

Finally, the coordinate subspaces corresponding to different self-dual strands, pairs of distinct dual strands and singleton coordinate pairs are mutually orthogonal. Taking the direct sum of their Lagrangian lifts therefore gives a lift of $x$ by Lemma~\ref{GSp_subspace_version_lifting}. Consequently, once the lifting problem for $\mathrm{GL}_n$ is solved, it remains to construct Lagrangian lifts for self-dual strands.

\section{Paths and the matrix joining their endpoints}\label{path_section}

In this section, we develop the two main ingredients of our lifting construction. We first explain the idea in the case of $\mathrm{GL}_n$. As discussed in the preceding section, we may construct a lift for each strand separately and then take their direct sum. Indeed, if a nontrivial strand $\mathcal S$ has $s$ vertices and rank $r_{\mathcal S}$, then $r_{\mathcal S}$ of its vertices belong to $S_0$ and the remaining $s-r_{\mathcal S}$ belong to its complement. Hence
$$
r_{\mathcal S}\leq r,\qquad s-r_{\mathcal S}\leq n-r,
$$
and consequently
$$
\max\{r_{\mathcal S},s-r_{\mathcal S}\}+1\leq\max\{r,n-r\}+1.
$$
Thus, to establish the desired ramification bound, it suffices to consider a single nontrivial strand $\mathcal S$ of rank $r$ whose support is $\{1,\ldots,n\}$.

We divide the vertices of $\mathcal S$ into two subsets
$$
\{1,\ldots,r\}\qquad\text{and}\qquad\{r+1,\ldots,n\}.
$$
Removing all arrows joining these two subsets decomposes $\mathcal S$ into directed paths. We call a path whose vertices belong to $\{1,\ldots,r\}$ a \textit{small path} and a path whose vertices belong to $\{r+1,\ldots,n\}$ a \textit{large path}. Since small and large paths alternate as we travel along the strand, there are equally many small and large paths.

To each small path we shall associate a $K$-subspace $V$ of the ambient coordinate space spanned by its vertices, together with a $K$-linear functional $\eta$ defined on the entire ambient coordinate space. The purpose of this construction is to control the coordinates occurring on the path at each step of the lattice chain. For a large path, we carry out the same construction in the dual of the corresponding ambient coordinate space.

\smallskip\noindent\emph{Small paths.}
Let $P$ be a small path. Identifying $P$ with its set of vertices, we wish to recover the sequence
$$
S_0\cap P,\quad S_1\cap P,\quad\ldots,\quad S_r\cap P.
$$
The set $S_0\cap P$ consists of the first vertex of $P$ and the targets of its descending arrows, since the arrow entering its first vertex from a large path is necessarily descending and targets of descending arrows are initial indices. Let $a$ be the last vertex of $P$. We examine how $S_i\cap P$ changes as $i$ runs from $1$ to $r$. If $i\notin P$, then $S_i\cap P=S_{i-1}\cap P$, since the unique arrow entering $P$ from outside originates at a vertex greater than $r$. If $i\in P$ and $i\neq a$, then $i$ is replaced by its successor in $P$, so the cardinality of $S_i\cap P$ remains unchanged. Finally, if $i=a$, then $a$ is replaced by the first vertex of a large path, and hence the cardinality decreases by one. Consequently,
$$
|S_i\cap P|=
\begin{cases}
|S_0\cap P|, & 0\leq i<a,\\
|S_0\cap P|-1, & a\leq i\leq r.
\end{cases}
$$

Since the reduction of the intersection of a fixed $K$-subspace with any lattice has constant dimension, we cannot recover the entire sequence using $V$ alone. This is where the linear functional $\eta$ comes into play. We shall construct $V$ and $\eta$ so that the lattice intersections of $V$ recover the prescribed coordinates for $0\leq i<a$, while those of $\ker(\eta|_V)$ recover the prescribed coordinates for $a\leq i\leq r$. Moreover, the functional $\eta$ identifies the one-dimensional quotient
$$
V/\ker(\eta|_V)
$$
with $K$, allowing us to describe the interaction between different paths in terms of scalars.

\smallskip\noindent\emph{Large paths.}
Let $Q$ be a large path. During the first $r$ steps of the lattice chain, the only change in the coordinates belonging to $Q$ occurs when its first vertex is inserted by the last vertex of a small path. During the remaining $n-r$ steps, the replacements along the arrows of $Q$ take place, and its last vertex is eventually replaced by the first vertex of a small path.

To apply the same construction as for small paths, we pass to the dual lattice chain and proceed in reverse order. Recall that the annihilator of a coordinate subspace is the coordinate subspace in the dual space indexed by the complementary set of indices. Thus, for a large path $Q$, we consider the sequence
$$
Q\setminus S_n,\quad Q\setminus S_{n-1},\quad\ldots,\quad Q\setminus S_r.
$$
The key observation is that taking complements and reversing the order of the lattice chain preserves the replacement arrows. Indeed, if
$$
S_a=(S_{a-1}\setminus\{a\})\cup\{b\},
$$
then
$$
\{1,\ldots,n\}\setminus S_{a-1}
=
\bigl((\{1,\ldots,n\}\setminus S_a)\setminus\{a\}\bigr)\cup\{b\}.
$$
Thus the same replacement $a\to b$ occurs when passing from the complement of $S_a$ to that of $S_{a-1}$.

With respect to the decreasing order $n,n-1,\ldots,r+1$, the large path $Q$ therefore plays exactly the same role as a small path in the original lattice chain. In particular, the number of coordinates on $Q$ decreases by one when its last vertex is processed. We can consequently apply the same construction of a subspace and a linear functional in the dual space.

\begin{ex}\label{path_decomposition_example}
We revisit the strand of rank $3$ on six vertices in~\cite[Example~3.16]{LiUniform}. As before, we circle the initial indices. The dashed arrows are those joining the two subsets $\{1,2,3\}$ and $\{4,5,6\}$. Removing these arrows gives a small path $P$ and a large path $Q$.
$$
\begin{tikzpicture}[baseline=(current bounding box.center)]
\foreach \a in {90,30,-90,-150}{
  \draw[strand arrow] ({\a-16}:1.2) arc[start angle={\a-16},end angle={\a-44},radius=1.2];
}
\foreach \a in {-30,150}{
  \draw[strand arrow,densely dashed] ({\a-16}:1.2) arc[start angle={\a-16},end angle={\a-44},radius=1.2];
}
\node[initial index] at (90:1.2) {$1$};
\node[strand vertex] at (30:1.2) {$3$};
\node[initial index] at (-30:1.2) {$2$};
\node[strand vertex] at (-90:1.2) {$4$};
\node[strand vertex] at (-150:1.2) {$6$};
\node[initial index] at (150:1.2) {$5$};
\end{tikzpicture}
\qquad\xrightarrow{\text{cut}}\qquad
\begin{array}{l}
P\colon 1\longrightarrow 3\longrightarrow 2,\\[6pt]
Q\colon 4\longrightarrow 6\longrightarrow 5.
\end{array}
$$

Starting with $S_0=\{1,2,5\}$, the first three steps give
$$
\{1,2,5\}\xrightarrow{1\to 3}\{2,3,5\}
\xrightarrow{2\to 4}\{3,4,5\}
\xrightarrow{3\to 2}\{2,4,5\}.
$$
Restricting to the vertices of $P$, we obtain
$$
\{1,2\}\longrightarrow\{2,3\}\longrightarrow\{3\}\longrightarrow\{2\}.
$$
Notice that the last vertex of $P$ is $2$, although its largest vertex is $3$. At step $2$, the index $2$ is replaced by the first vertex $4$ of $Q$, leaving only $3$ on $P$. At step $3$, the index $2$ reappears on $P$, this time replacing $3$. Thus we seek a two-dimensional subspace $V$ whose lattice intersections recover $\{1,2\}$ and $\{2,3\}$ at steps $0$ and $1$, respectively, together with a linear functional $\eta$ such that the line $\ker(\eta|_V)$ recovers $\{3\}$ and $\{2\}$ at steps $2$ and $3$, respectively.

For the large path $Q$, we consider the complements of $S_6,S_5,S_4,S_3$ in this order. We obtain
$$
\{3,4,6\}\xrightarrow{6\to 5}\{3,4,5\}
\xrightarrow{5\to 1}\{1,3,4\}
\xrightarrow{4\to 6}\{1,3,6\}.
$$
Restricting to the vertices of $Q$, we obtain
$$
\{4,6\}\longrightarrow\{4,5\}\longrightarrow\{4\}\longrightarrow\{6\}.
$$
The same phenomenon occurs at the last vertex $5$ of $Q$. The arrow $5\to 1$ replaces $5$ by the first vertex of $P$, leaving only $4$ on $Q$. We can therefore apply the same construction to $Q$ in the dual space, with the vertices ordered as $6,5,4$.
\end{ex}

\smallskip\noindent\emph{Joining the paths.}
Having constructed a subspace and a linear functional for each path, we need to recover the arrows removed in the decomposition of $\mathcal S$. In Example~\ref{path_decomposition_example}, these are the two arrows $2\to 4$ and $5\to 1$.

More generally, suppose that there are $t$ small paths and $t$ large paths. Each small path contributes a one-dimensional quotient through its linear functional, and the same holds for each large path in the dual space. We are thus led to consider a $t\times t$ matrix $T$ describing the interaction between these two collections of one-dimensional quotients.

There are two sets of conditions that the matrix $T$ must satisfy. During the first $r$ steps, whenever the last vertex of a small path is removed, the first vertex of the corresponding large path must appear. These replacements impose conditions on the subspaces spanned by the successive columns of $T$. Similarly, when we consider the dual lattice chain in reverse order, the arrows from large paths to small paths impose analogous conditions on the successive rows of $T$. In the Siegel case, the symmetry of a self-dual strand allows us to choose $T$ to be symmetric, which ensures that the resulting subspace is Lagrangian.

We now give the construction of the subspace and the linear functional associated with a path, followed by the construction of the matrix $T$. The valuation estimates obtained in both constructions will be essential for establishing the optimal ramification bounds.

\subsection{A subspace and a functional for one path}

We give a common construction for small and large paths by numbering the coordinates in the order in which they are processed. For a small path, we take $m=r$ and retain the usual order $1,\ldots,r$. For a large path, we take $m=n-r$ and relabel the dual basis vectors $v_n^\vee,\ldots,v_{r+1}^\vee$ as $v_1,\ldots,v_m$, respectively. In both cases, we use the standard lattice chain of \S\ref{lattice_section} with $n$ replaced by $m$.

Let $P$ be a directed path with distinct vertices in $\{1,\ldots,m\}$. Denote its first and last vertices by $a$ and $b$, respectively, and let $\alpha$ and $\beta$ be the numbers of ascending and descending arrows of $P$ in the given order. Thus $|P|=\alpha+\beta+1$. Put
$$
K^P=\bigoplus_{j\in P}Kv_j,\qquad
\mathcal O^P=\bigoplus_{j\in P}\mathcal O v_j.
$$
Note that the restriction of the $i$-th lattice to $K^P$ is given by
$$
K^P\cap(\Lambda_i\otimes\mathcal O)
=\bigoplus_{\substack{j\in P\\ j\leq i}}\mathcal O v_j
\oplus\bigoplus_{\substack{j\in P\\ j>i}}\mathcal O pv_j.
$$
In particular, the $j$-th coordinate at step $i$ is taken with respect to $v_j$ if $j\leq i$ and $pv_j$ if $j>i$.

We first describe the sequence of subsets of $P$ that we wish to recover. Let $I_0(P)$ consist of $a$ and the targets of the descending arrows of $P$. For $1\leq i\leq m$, define
$$
I_i(P)=
\begin{cases}
I_{i-1}(P), & i\notin P,\\
(I_{i-1}(P)\setminus\{i\})\cup\{j\}, & \text{if }i\to j\text{ is an arrow of }P,\\
I_{i-1}(P)\setminus\{b\}, & i=b.
\end{cases}
$$
Thus the first vertex $a$ belongs to $I_i(P)$ precisely when $i<a$. For any other vertex $j$ with incoming arrow $d\to j$, we have
$$
j\in I_i(P)\quad\Longleftrightarrow\quad
\begin{cases}
d\leq i<j, & d<j,\\
i<j\text{ or }i\geq d, & d>j.
\end{cases}
$$
In particular,
$$
|I_i(P)|=
\begin{cases}
\beta+1, & 0\leq i<b,\\
\beta, & b\leq i\leq m.
\end{cases}
$$
In the notation of the preceding discussion, for a small path $P$, we have $I_i(P)=S_i\cap P$. If $P$ is obtained by relabeling a large path $Q$, then $I_i(P)$ corresponds to $Q\setminus S_{n-i}$ under the above relabeling.

The following lemma realizes this sequence by means of a subspace $V$ and a linear functional $\eta$. The additional conditions on the values of $\eta$ will be used later to join the paths.

\begin{lem}\label{lem_path}
Suppose that $e\geq |P|$. There exist a $K$-subspace $V\subset K^P$ of dimension $\beta+1$ and a $K$-linear functional
$$
\eta\colon K^P\longrightarrow K
$$
satisfying the following conditions.
\begin{enumerate}
\item We have $\eta(\mathcal O^P)\subset\mathcal O$ and
$$
\eta\left(\sum_{j\in P}x_jv_j\right)\equiv x_a\pmod{\pi}
\qquad\text{for all }x_j\in\mathcal O.
$$

\item For every $0\leq i<b$, the image of $V\cap(\Lambda_i\otimes\mathcal O)$ in $\Lambda_i\otimes k$ is the coordinate subspace indexed by $I_i(P)$. Moreover,
$$
\eta\bigl(V\cap(\Lambda_i\otimes\mathcal O)\bigr)\subset p\pi^{-\alpha}\mathcal O.
$$

\item For every $b\leq i\leq m$, the image of $\ker(\eta|_V)\cap(\Lambda_i\otimes\mathcal O)$ in $\Lambda_i\otimes k$ is the coordinate subspace indexed by $I_i(P)$. Moreover, for each such $i$, there exists
$$
x^0\in V\cap(\Lambda_i\otimes\mathcal O)
\qquad\text{such that}\qquad \eta(x^0)=\pi^\beta.
$$
\end{enumerate}
In particular, the image of $V\cap\mathcal O^P$ in $\mathcal O^P/\pi\mathcal O^P$ is the coordinate subspace indexed by $I_0(P)$.
\end{lem}

\begin{proof}
The last assertion follows from (2) at $i=0$, since
$$
V\cap(\Lambda_0\otimes\mathcal O)=p(V\cap\mathcal O^P).
$$
We shall repeatedly use the fact that the intersection of a $K$-subspace with a lattice is a direct summand of the lattice whose rank equals the dimension of the subspace. Thus, to determine its reduction, it suffices to exhibit that many vectors in the intersection with linearly independent reductions.

We proceed by induction on the number of vertices of $P$.

\smallskip\noindent\emph{The case of a single vertex.}
If $P$ consists of a single vertex $a$, then $a=b$ and $\alpha=\beta=0$. Take
$$
V=Kv_a,\qquad \eta(x_av_a)=x_a.
$$
Clearly (1) holds. For $0\leq i<a$, we have
$$
V\cap(\Lambda_i\otimes\mathcal O)=\mathcal O pv_a,
\qquad
\eta\bigl(V\cap(\Lambda_i\otimes\mathcal O)\bigr)=p\mathcal O.
$$
For $a\leq i\leq m$, we have $\ker(\eta|_V)=0$, in agreement with $I_i(P)=\emptyset$, and we may take $x^0=v_a$. This proves the lemma in this case.

\smallskip\noindent\emph{The induction step.}
Suppose that the lemma holds for $P$, and let $P'$ be obtained from $P$ by adjoining a new vertex $c$ and the arrow $b\to c$. Throughout the induction step, $\alpha$ and $\beta$ denote the numbers of ascending and descending arrows of $P$, respectively. Put
$$
s=|P|=\alpha+\beta+1
$$
and assume that $e\geq |P'|=s+1$. Let $V$ and $\eta$ be given by the induction hypothesis. Under the decomposition
$$
K^{P'}=K^P\oplus Kv_c,
$$
we write $(x,z)$ for the vector $x+zv_c$, where $x\in K^P$ and $z\in K$.

Notice that adjoining $c$ does not change the steps at which any of the vertices of $P$ occur. In other words,
$$
I_i(P')\cap P=I_i(P)\qquad(0\leq i\leq m).
$$
We distinguish two cases according to whether the new arrow $b\to c$ is ascending or descending.

\smallskip\noindent\emph{Case 1. The arrow $b\to c$ is ascending.}

In this case $b<c$, and $P'$ has $\alpha+1$ ascending arrows and $\beta$ descending arrows. The new vertex $c$ belongs to $I_i(P')$ precisely when $b\leq i<c$. Thus
$$
I_i(P')=
\begin{cases}
I_i(P), & 0\leq i<b,\\
I_i(P)\cup\{c\}, & b\leq i<c,\\
I_i(P), & c\leq i\leq m.
\end{cases}
$$
Since the number of initial indices remains unchanged, we construct $V'$ as the graph of a linear functional on $V$. More precisely, put
$$
V'=\{(x,\pi^{\alpha+1}\eta(x))\mid x\in V\}
$$
and define $\eta'\colon K^{P'}\to K$ by
$$
\eta'(x,z)=\eta(x).
$$
Clearly $\dim_K V'=\beta+1$. Since $\eta'$ is the extension of $\eta$ by zero on $Kv_c$, condition (1) follows immediately from the induction hypothesis. Moreover,
$$
\ker(\eta'|_{V'})=\{(x,0)\mid x\in\ker(\eta|_V)\}.
$$

We first verify the prescribed reductions in condition (2).

For $0\leq i<b$, every $x\in V\cap(\Lambda_i\otimes\mathcal O)$ satisfies
$$
\pi^{\alpha+1}\eta(x)\in\pi^{\alpha+1}p\pi^{-\alpha}\mathcal O=p\pi\mathcal O.
$$
Since $i<c$, the basis vector corresponding to the index $c$ in $\Lambda_i\otimes\mathcal O$ is $pv_c$. Consequently,
$$
(x,\pi^{\alpha+1}\eta(x))\in V'\cap(\Lambda_i\otimes\mathcal O)
$$
has the same reduction as $x$. By the induction hypothesis, we obtain precisely the coordinates indexed by $I_i(P')=I_i(P)$.

For $b\leq i<c$, the induction hypothesis gives the coordinates indexed by $I_i(P)$ from the reduction of
$$
\ker(\eta|_V)\cap(\Lambda_i\otimes\mathcal O).
$$
For every $x$ in this intersection, the vector $(x,0)$ belongs to $V'\cap(\Lambda_i\otimes\mathcal O)$. It remains to obtain the additional coordinate $c$. By condition (3) for $P$ at step $i$, we may choose
$$
x^0\in V\cap(\Lambda_i\otimes\mathcal O)
\qquad\text{with}\qquad \eta(x^0)=\pi^\beta.
$$
Since $s=\alpha+\beta+1$, we have
$$
\pi^{\alpha+1}\eta(p\pi^{-s}x^0)
=p\pi^{\alpha+\beta+1-s}=p.
$$
Hence
$$
(p\pi^{-s}x^0,p)\in V'\cap(\Lambda_i\otimes\mathcal O).
$$
On the other hand, our assumption on the ramification index gives
$$
v_\pi(p\pi^{-s})=e-s\geq1.
$$
Thus the first component vanishes upon reduction, while the second component gives the reduction of $pv_c$. Together with the preceding vectors, we obtain all $\beta+1$ coordinates prescribed by $I_i(P')$.

We now verify the valuation estimate in condition (2). For every $0\leq i<c$, if $(x,z)\in V'\cap(\Lambda_i\otimes\mathcal O)$, then
$$
z=\pi^{\alpha+1}\eta(x)\in p\mathcal O.
$$
It follows that
$$
\eta'(x,z)=\eta(x)\in p\pi^{-(\alpha+1)}\mathcal O,
$$
as required.

Finally, for $c\leq i\leq m$, we have $I_i(P')=I_i(P)$. The description of $\ker(\eta'|_{V'})$ above, together with condition (3) for $P$, gives the prescribed reduction. Moreover, choosing $x^0$ as in condition (3) for $P$ at step $i$, we obtain
$$
(x^0,\pi^{\alpha+1}\eta(x^0))=(x^0,\pi^s)\in V'\cap(\Lambda_i\otimes\mathcal O)
$$
and
$$
\eta'(x^0,\pi^s)=\eta(x^0)=\pi^\beta.
$$
This proves condition (3) for $P'$ and completes the induction step in this case.

\smallskip\noindent\emph{Case 2. The arrow $b\to c$ is descending.}

In this case $c<b$, and $P'$ has $\alpha$ ascending arrows and $\beta+1$ descending arrows. The new vertex $c$ is an initial index of $P'$. It is removed at step $c$ and reappears at step $b$. Thus
$$
I_i(P')=
\begin{cases}
I_i(P)\cup\{c\}, & 0\leq i<c,\\
I_i(P), & c\leq i<b,\\
I_i(P)\cup\{c\}, & b\leq i\leq m.
\end{cases}
$$
Since the number of initial indices increases by one, we put
$$
V'=V\oplus Kv_c
$$
and define $\eta'\colon K^{P'}\to K$ by
$$
\eta'(x,z)=\eta(x)-\pi^{\beta+1}z.
$$
Clearly $\dim_K V'=\beta+2$. Since the coefficient of $z$ belongs to $\pi\mathcal O$, we have $\eta'(\mathcal O^{P'})\subset\mathcal O$ and
$$
\eta'(x,z)\equiv\eta(x)\equiv x_a\pmod{\pi}
$$
for every $(x,z)\in\mathcal O^{P'}$. Thus condition (1) holds. Moreover,
$$
\ker(\eta'|_{V'})=\{(x,\pi^{-(\beta+1)}\eta(x))\mid x\in V\}.
$$

For $0\leq i<c$, we have
$$
V'\cap(\Lambda_i\otimes\mathcal O)
=\bigl(V\cap(\Lambda_i\otimes\mathcal O)\bigr)\oplus\mathcal O pv_c.
$$
By the induction hypothesis, its reduction is the coordinate subspace indexed by $I_i(P)\cup\{c\}=I_i(P')$. Furthermore, for every $(x,z)$ in this intersection, we have
$$
\eta(x)\in p\pi^{-\alpha}\mathcal O,\qquad z\in p\mathcal O.
$$
Consequently,
$$
\eta'(x,z)=\eta(x)-\pi^{\beta+1}z\in p\pi^{-\alpha}\mathcal O.
$$
This proves condition (2) for $P'$.

We next verify the prescribed reductions in condition (3).

For $c\leq i<b$, we wish to recover $I_i(P')=I_i(P)$ using $\ker(\eta'|_{V'})$. For every $x\in V\cap(\Lambda_i\otimes\mathcal O)$, condition (2) for $P$ gives
$$
v_\pi\bigl(\pi^{-(\beta+1)}\eta(x)\bigr)
\geq e-\alpha-\beta-1=e-s\geq1.
$$
Since $i\geq c$, the basis vector corresponding to the index $c$ is now $v_c$. Hence
$$
(x,\pi^{-(\beta+1)}\eta(x))\in\ker(\eta'|_{V'})\cap(\Lambda_i\otimes\mathcal O)
$$
has the same reduction as $x$. By the induction hypothesis, we obtain precisely the $\beta+1$ coordinates indexed by $I_i(P)$.

For $b\leq i\leq m$, the vectors $(x,0)$ with
$$
x\in\ker(\eta|_V)\cap(\Lambda_i\otimes\mathcal O)
$$
belong to $\ker(\eta'|_{V'})$ and recover the coordinates indexed by $I_i(P)$. To obtain the additional coordinate $c$, choose $x^0$ as in condition (3) for $P$ at step $i$. Then
$$
\eta'(\pi x^0,1)=\pi\eta(x^0)-\pi^{\beta+1}=0.
$$
Thus
$$
(\pi x^0,1)\in\ker(\eta'|_{V'})\cap(\Lambda_i\otimes\mathcal O)
$$
and its reduction is precisely the coordinate vector of index $c$. Together, these vectors give the prescribed reduction indexed by $I_i(P')$.

Finally, for every $c\leq i\leq m$, we have
$$
(0,-1)\in V'\cap(\Lambda_i\otimes\mathcal O)
$$
and
$$
\eta'(0,-1)=\pi^{\beta+1}.
$$
This proves condition (3) for $P'$ and completes the induction.
\end{proof}

We return to Example~\ref{path_decomposition_example} to illustrate the construction in the proof of Lemma~\ref{lem_path}.

\begin{ex}\label{path_construction_example}
Recall that removing the arrows $2\to4$ and $5\to1$ from the strand in Example~\ref{path_decomposition_example} gives the small path $P$ and the large path $Q$
$$
P\colon 1\longrightarrow3\longrightarrow2,
\qquad
Q\colon 4\longrightarrow6\longrightarrow5.
$$
Since each path has three vertices, the assumption $e\geq3$ suffices to apply Lemma~\ref{lem_path} to both paths.

\smallskip\noindent\emph{The small path $P$.}
We start with the single vertex $1$, for which we take the line $Kv_1$ and the linear functional $x_1v_1\mapsto x_1$.

Adjoining the ascending arrow $1\to3$, we are in Case~1 of the proof of Lemma~\ref{lem_path}, with $\alpha=\beta=0$. We obtain the line spanned by
$$
u_1=v_1+\pi v_3,
$$
together with the linear functional on $Kv_1\oplus Kv_3$ given by
$$
x_1v_1+x_3v_3\longmapsto x_1.
$$
We next adjoin the descending arrow $3\to2$. Applying Case~2 with $\alpha=1$ and $\beta=0$, we obtain
$$
V_P=Ku_1\oplus Kv_2,\qquad
\eta_P(x_1v_1+x_2v_2+x_3v_3)=x_1-\pi x_2.
$$
In particular,
$$
\ker(\eta_P|_{V_P})=Kw_P,
\qquad
w_P=\pi u_1+v_2=\pi v_1+v_2+\pi^2v_3.
$$

Since the last vertex of $P$ is $2$, we use $V_P$ at steps $0$ and $1$ and $\ker(\eta_P|_{V_P})$ at steps $2$ and $3$. The following table gives an $\mathcal O$-basis of the intersection of the indicated subspace with $\Lambda_i\otimes\mathcal O$ and the coordinate indices obtained upon reduction.
$$
\begin{array}{c|c|c|c}
i & \text{Subspace} & \text{Basis of the intersection} & S_i\cap P\\ \hline
0 & V_P & pu_1,\ pv_2 & \{1,2\}\\
1 & V_P & pv_2,\ (p/\pi)u_1 & \{2,3\}\\
2 & \ker(\eta_P|_{V_P}) & (p/\pi^2)w_P & \{3\}\\
3 & \ker(\eta_P|_{V_P}) & w_P & \{2\}
\end{array}
$$

To see how the same line recovers two different coordinates, observe that at step $2$ we have
$$
\frac{p}{\pi^2}w_P
=\frac{p}{\pi}v_1+\frac{p}{\pi^2}v_2+pv_3.
$$
Since $e\geq3$, the first two coefficients belong to $\pi\mathcal O$. Thus this vector reduces to the third coordinate vector with respect to the basis $v_1,v_2,pv_3$ of $K^P\cap(\Lambda_2\otimes\mathcal O)$. At step $3$, the restricted lattice has basis $v_1,v_2,v_3$, and $w_P$ reduces to the second coordinate vector.

\smallskip\noindent\emph{The large path $Q$.}
Recall that for the large path $Q$, we wish to recover the complements of the prescribed coordinate subspaces in reverse order. This naturally leads us to consider the dual lattice chain.

Let $v_1^\vee,\ldots,v_6^\vee$ be the basis of $(\Lambda_6\otimes K)^\vee$ dual to $v_1,\ldots,v_6$, so that
$$
v_j^\vee(v_l)=
\begin{cases}
1, & j=l,\\
0, & j\neq l.
\end{cases}
$$
Recall that under our identification of the lattices with their images in $\Lambda_6\otimes K$, we have
$$
\Lambda_i\otimes\mathcal O
=\bigoplus_{j\leq i}\mathcal O v_j
\oplus\bigoplus_{j>i}\mathcal O pv_j.
$$
Taking the dual lattice with respect to the natural pairing, we obtain
$$
(\Lambda_i\otimes\mathcal O)^\vee
=\bigoplus_{j\leq i}\mathcal O v_j^\vee
\oplus\bigoplus_{j>i}\mathcal O p^{-1}v_j^\vee.
$$
Multiplying by $p$, we have
$$
p(\Lambda_i\otimes\mathcal O)^\vee
=\bigoplus_{j\leq i}\mathcal O pv_j^\vee
\oplus\bigoplus_{j>i}\mathcal O v_j^\vee.
$$
The pairing
$$
(\Lambda_i\otimes\mathcal O)\times p(\Lambda_i\otimes\mathcal O)^\vee
\longrightarrow\mathcal O,\qquad
(x,y)\longmapsto\frac{y(x)}{p}
$$
is perfect, and the displayed bases of the two lattices are dual to each other with respect to this pairing. In particular, upon reduction modulo $\pi$, the annihilator of the coordinate subspace indexed by $S_i$ is the coordinate subspace indexed by its complement.

Restricting to the coordinates of $Q$ and proceeding from $i=6$ to $i=3$, we obtain the following sequence of lattice bases
$$
\begin{array}{c|ccc}
i & \multicolumn{3}{c}{\text{Basis}}\\ \hline
6 & pv_4^\vee & pv_5^\vee & pv_6^\vee\\
5 & pv_4^\vee & pv_5^\vee & v_6^\vee\\
4 & pv_4^\vee & v_5^\vee & v_6^\vee\\
3 & v_4^\vee & v_5^\vee & v_6^\vee
\end{array}
$$
Thus, with respect to the order $6,5,4$, we recover precisely the standard lattice chain considered in Lemma~\ref{lem_path}. This explains why we apply the lemma to the large path in the dual space with the reverse order of the vertices.

With respect to this order, the arrow $4\to6$ is descending and the arrow $6\to5$ is ascending. We start with the single vertex $4$, for which we take the line $Kv_4^\vee$ and the linear functional $y_4v_4^\vee\mapsto y_4$. Adjoining the descending arrow $4\to6$, we apply Case~2 of the proof of Lemma~\ref{lem_path} with $\alpha=\beta=0$ and obtain the plane
$$
Kv_4^\vee\oplus Kv_6^\vee
$$
together with the linear functional
$$
y_4v_4^\vee+y_6v_6^\vee\longmapsto y_4-\pi y_6.
$$
We next adjoin the ascending arrow $6\to5$. Applying Case~1 with $\alpha=0$ and $\beta=1$, we obtain the subspace defined by the equation
$$
y_5=\pi(y_4-\pi y_6).
$$
More explicitly, putting
$$
u_4=v_4^\vee+\pi v_5^\vee,\qquad
u_6=v_6^\vee-\pi^2v_5^\vee,
$$
we obtain
$$
V_Q=Ku_4\oplus Ku_6,\qquad
\eta_Q\left(\sum_{j=4}^6y_jv_j^\vee\right)=y_4-\pi y_6.
$$
In particular,
$$
\ker(\eta_Q|_{V_Q})=Kw_Q,
\qquad
w_Q=\pi u_4+u_6=\pi v_4^\vee+v_6^\vee.
$$

Since the last vertex of $Q$ is $5$, we use $V_Q$ at steps $6$ and $5$ and $\ker(\eta_Q|_{V_Q})$ at steps $4$ and $3$. The following table gives an $\mathcal O$-basis of the intersection of the indicated subspace with $p(\Lambda_i\otimes\mathcal O)^\vee$ and the coordinate indices obtained upon reduction.
$$
\begin{array}{c|c|c|c}
i & \text{Subspace} & \text{Basis of the intersection} & Q\setminus S_i\\ \hline
6 & V_Q & pu_4,\ pu_6 & \{4,6\}\\
5 & V_Q & pu_4,\ -(p/\pi^2)u_6 & \{4,5\}\\
4 & \ker(\eta_Q|_{V_Q}) & (p/\pi)w_Q & \{4\}\\
3 & \ker(\eta_Q|_{V_Q}) & w_Q & \{6\}
\end{array}
$$

For instance, the transition from $i=5$ to $i=4$ corresponds to the removal of the last vertex $5$ of $Q$. At $i=4$, the vector
$$
\frac{p}{\pi}w_Q=pv_4^\vee+\frac{p}{\pi}v_6^\vee
$$
reduces to the coordinate vector of index $4$. At $i=3$, the vector $w_Q$ reduces to the coordinate vector of index $6$.

Finally, we verify the additional conditions on the values of the two linear functionals. For both paths, we have $\alpha=\beta=1$. In the tables of lattice intersections for $P$ and $Q$, the images of the first two lattice intersections under the corresponding linear functional are $p\mathcal O$ and $p\pi^{-1}\mathcal O$, respectively, as required by condition~(2) of Lemma~\ref{lem_path}. For condition~(3), we may take $x^0=-v_2$ for $P$ and $x^0=-u_6$ for $Q$ at both of the remaining steps, since
$$
\eta_P(-v_2)=\eta_Q(-u_6)=\pi.
$$
\end{ex}

In the preceding example, we have constructed the subspaces and linear functionals associated with the two paths separately. It remains to recover the two arrows $2\to4$ and $5\to1$ removed from the original strand. More generally, given $t$ small paths and $t$ large paths, we need to join their endpoints in such a way that the prescribed coordinate replacements in both directions are realized by a single $K$-subspace. For this purpose, we shall construct a $t\times t$ matrix with suitable conditions on its columns and rows.

\subsection{A matrix prescribing the two orders of appearance}

We now turn to the problem of joining the small and large paths. Suppose that the decomposition of $\mathcal S$ gives $t$ small paths and $t$ large paths. Denote the small paths by $P_1,\ldots,P_t$, arranged in increasing order of their last vertices, and the large paths by $Q_1,\ldots,Q_t$, arranged in decreasing order of their last vertices. Thus the last vertices of the small paths are processed in the order $P_1,\ldots,P_t$ in the original lattice chain, while those of the large paths are processed in the order $Q_1,\ldots,Q_t$ in the reversed dual lattice chain.

The arrows removed in the decomposition of $\mathcal S$ determine two permutations $\sigma$ and $\tau$ of $\{1,\ldots,t\}$ as follows. For each $1\leq i\leq t$, the last vertex of $P_i$ is joined to the first vertex of $Q_{\sigma(i)}$, and the last vertex of $Q_i$ is joined to the first vertex of $P_{\tau(i)}$.

Recall that each path contributes a one-dimensional quotient through the linear functional constructed in Lemma~\ref{lem_path}. We shall use a $t\times t$ matrix $T$ to describe the interaction between these quotients. To motivate the conditions that we impose on $T$, consider the first $r$ steps of the lattice chain. Once the last vertices of $P_1,\ldots,P_j$ have been processed, the additional coordinates appearing on the large paths are precisely the first vertices of
$$
Q_{\sigma(1)},\ldots,Q_{\sigma(j)}.
$$
We wish to recover these coordinates from the subspace spanned by the first $j$ columns of $T$. Similarly, in the reversed dual lattice chain, once the last vertices of $Q_1,\ldots,Q_j$ have been processed, the additional coordinates appearing on the small paths are precisely the first vertices of
$$
P_{\tau(1)},\ldots,P_{\tau(j)}.
$$
We wish to recover these coordinates from the subspace spanned by the first $j$ rows of the same matrix $T$.

The following lemma shows that these two requirements can be satisfied simultaneously, with suitable control on the valuations of the entries of $T$ and its inverse.

\begin{lem}\label{matrix_lem}
Let $\sigma$ and $\tau$ be two permutations of $\{1,\ldots,t\}$, where $t\geq1$. There exists a matrix $T\in\mathrm{GL}_t(K)$ satisfying the following conditions.
\begin{enumerate}
\item We have
$$
T\in\pi M_t(\mathcal O),\qquad
\pi^tT^{-1}\in M_t(\mathcal O).
$$

\item For every $0\leq j\leq t$, let $F_j$ be the $K$-subspace of $K^t$ spanned by the first $j$ columns of $T$. Then the image of $F_j\cap\mathcal O^t$ in $k^t$ is the coordinate subspace indexed by
$$
\{\sigma(1),\ldots,\sigma(j)\}.
$$

\item For every $0\leq j\leq t$, let $G_j$ be the $K$-subspace of $K^t$ spanned by the first $j$ columns of $T^{\mathsf T}$. Then the image of $G_j\cap\mathcal O^t$ in $k^t$ is the coordinate subspace indexed by
$$
\{\tau(1),\ldots,\tau(j)\}.
$$
\end{enumerate}
Moreover, if $\sigma=\tau$, we may choose $T$ to be symmetric.
\end{lem}

\begin{proof}
We proceed by induction on $t$. For $t=1$, it suffices to take $T=(\pi)$.

Suppose that $t\geq2$ and that the lemma holds for $t-1$.

\smallskip\noindent\emph{Reduction to permutations of $\{1,\ldots,t-1\}$.}
We first construct a permutation $\sigma'$ of $\{1,\ldots,t-1\}$ by removing $t$ from the cycle decomposition of $\sigma$. More precisely, if $\sigma(t)=t$, we simply restrict $\sigma$ to $\{1,\ldots,t-1\}$. Otherwise, put
$$
a=\sigma^{-1}(t),\qquad b=\sigma(t).
$$
In the cycle of $\sigma$ containing $t$, we replace
$$
a\longrightarrow t\longrightarrow b
\qquad\text{by}\qquad
a\longrightarrow b,
$$
leaving all other arrows unchanged. Equivalently,
$$
\sigma'(i)=
\begin{cases}
\sigma(i), & i\neq a,\\
b, & i=a.
\end{cases}
$$
We construct $\tau'$ from $\tau$ in the same way.

By the induction hypothesis, there exists a matrix $T'\in\mathrm{GL}_{t-1}(K)$ satisfying the three conditions of the lemma for $\sigma'$ and $\tau'$. In particular,
$$
T'\in\pi M_{t-1}(\mathcal O),\qquad
\pi^{t-1}(T')^{-1}\in M_{t-1}(\mathcal O).
$$
For $0\leq j\leq t-1$, let $F'_j$ and $G'_j$ denote the $K$-subspaces of $K^{t-1}$ spanned by the first $j$ columns of $T'$ and its transpose $(T')^{\mathsf T}$, respectively.

\smallskip\noindent\emph{Construction of the matrix $T$.}
Suppose first that $\sigma(t)\neq t$. By construction, for $0\leq j<a$, we have
$$
\{\sigma(1),\ldots,\sigma(j)\}
=\{\sigma'(1),\ldots,\sigma'(j)\},
$$
whereas for $a\leq j<t$, we have
$$
\{\sigma(1),\ldots,\sigma(j)\}
=\bigl(\{\sigma'(1),\ldots,\sigma'(j)\}\setminus\{b\}\bigr)\cup\{t\}.
$$
Thus, in passing from $T'$ to $T$, we need to preserve the prescribed reductions for $j<a$ and replace the coordinate $b$ by the coordinate $t$ for $a\leq j<t$.

For this purpose, we choose a column vector $u\in\mathcal O^{t-1}$ such that
$$
u^{\mathsf T}x=0\qquad\text{for every }x\in F'_{a-1}
$$
and
$$
u^{\mathsf T}x\equiv x_b\pmod{\pi}
\qquad\text{for every }x=(x_1,\ldots,x_{t-1})^{\mathsf T}\in\mathcal O^{t-1}.
$$
To see that such a choice is possible, observe that $F'_{a-1}\cap\mathcal O^{t-1}$ is a direct summand of $\mathcal O^{t-1}$. Since $\sigma'(a)=b$, the induction hypothesis implies that the $b$-th coordinate functional vanishes on the reduction of this direct summand. We may therefore define an $\mathcal O$-linear functional on $\mathcal O^{t-1}$ by setting it equal to zero on $F'_{a-1}\cap\mathcal O^{t-1}$ and lifting the $b$-th coordinate functional on a complementary direct summand. Since $F'_{a-1}\cap\mathcal O^{t-1}$ spans $F'_{a-1}$ over $K$, the resulting functional has the required properties.

If $\sigma(t)=t$, we simply take $u=0$.

Applying the same construction to $\tau$ and $(T')^{\mathsf T}$, we obtain a column vector $v\in\mathcal O^{t-1}$. When $t=2$, we may take each of $u$ and $v$ to be $0$ or $1$ according to whether the corresponding permutation fixes or moves $2$.

We now seek a matrix of the form
$$
T=
\begin{pmatrix}
\pi T' & T'v\\
u^{\mathsf T}T' & q
\end{pmatrix},
$$
where $q\in\pi\mathcal O$ is to be chosen. The choice of $u$ and $v$ will ensure conditions (2) and (3), respectively. It remains to choose $q$ so that $T$ is invertible and satisfies condition (1).

Put
$$
\delta=\pi^{-1}u^{\mathsf T}T'v.
$$
Since $T'\in\pi M_{t-1}(\mathcal O)$ and $u,v\in\mathcal O^{t-1}$, we have $\delta\in\mathcal O$. We take
$$
q=
\begin{cases}
0, & \delta\in\mathcal O^\times,\\
\delta+\pi, & \delta\in\pi\mathcal O.
\end{cases}
$$
Then $q\in\pi\mathcal O$ and, putting $z=q-\delta$, we have
$$
v_\pi(z)=
\begin{cases}
0, & \delta\in\mathcal O^\times,\\
1, & \delta\in\pi\mathcal O.
\end{cases}
$$

\smallskip\noindent\emph{Verification of condition (1).}
Since every entry of $T'$ belongs to $\pi\mathcal O$, it follows immediately from the construction that
$$
T\in\pi M_t(\mathcal O).
$$
To compute its inverse, we use the factorization
$$
T=
\begin{pmatrix}
I_{t-1} & 0\\
\pi^{-1}u^{\mathsf T} & 1
\end{pmatrix}
\begin{pmatrix}
\pi T' & 0\\
0 & z
\end{pmatrix}
\begin{pmatrix}
I_{t-1} & \pi^{-1}v\\
0 & 1
\end{pmatrix}.
$$
Since $T'$ is invertible and $z\neq0$, the matrix $T$ is invertible. Taking the inverse of each factor gives
$$
T^{-1}=
\begin{pmatrix}
\pi^{-1}(T')^{-1}+\pi^{-2}z^{-1}vu^{\mathsf T}
&-\pi^{-1}z^{-1}v\\
-\pi^{-1}z^{-1}u^{\mathsf T}
&z^{-1}
\end{pmatrix}.
$$
By the induction hypothesis,
$$
\pi^t\cdot\pi^{-1}(T')^{-1}
=\pi^{t-1}(T')^{-1}\in M_{t-1}(\mathcal O).
$$
Moreover, since $v_\pi(z)\leq1$ and $u,v\in\mathcal O^{t-1}$, we have
$$
\begin{aligned}
\pi^{-2}z^{-1}vu^{\mathsf T}&\in\pi^{-3}M_{t-1}(\mathcal O),\\
\pi^{-1}z^{-1}u,\ \pi^{-1}z^{-1}v&\in\pi^{-2}\mathcal O^{t-1},\\
z^{-1}&\in\pi^{-1}\mathcal O.
\end{aligned}
$$
Consequently, $\pi^tT^{-1}\in M_t(\mathcal O)$ whenever $t\geq3$.

It remains to consider $t=2$. In this case $T'=(\pi)$. If either $u=0$ or $v=0$, then the term $\pi^{-2}z^{-1}vu^{\mathsf T}$ vanishes. Otherwise, $u=v=1$, so that $\delta=1$ and $z=-1$. In either case, $\pi^2T^{-1}\in M_2(\mathcal O)$. This proves condition (1).

\smallskip\noindent\emph{Verification of condition (2).}
For $0\leq j<t$, the first $j$ columns of $T$ are obtained from the first $j$ columns of $T'$ by multiplying them by $\pi$ and adjoining the corresponding entries of the row $u^{\mathsf T}T'$. Hence
$$
F_j=\{(x,\pi^{-1}u^{\mathsf T}x)\mid x\in F'_j\}.
$$

If $\sigma(t)=t$, then $u=0$ and $F_j=F'_j\times\{0\}$ for every $j<t$. Condition (2) follows immediately from the induction hypothesis.

Suppose now that $\sigma(t)\neq t$. For $0\leq j<a$, we have $F'_j\subset F'_{a-1}$, and hence $u^{\mathsf T}$ vanishes on $F'_j$. Thus
$$
F_j=F'_j\times\{0\}.
$$
Since $\sigma(i)=\sigma'(i)$ for $i<a$, the induction hypothesis gives the required reduction.

For $a\leq j<t$, let $(x,c)$ be an arbitrary element of $F_j\cap\mathcal O^t$. By the description of $F_j$ above, we have
$$
x\in F'_j\cap\mathcal O^{t-1},\qquad u^{\mathsf T}x=\pi c.
$$
By the induction hypothesis, the only possibly nonzero coordinates of $x$ upon reduction are those indexed by $\sigma'(1),\ldots,\sigma'(j)$. Moreover, since $u^{\mathsf T}$ reduces to the $b$-th coordinate functional, we have
$$
x_b\equiv u^{\mathsf T}x\equiv0\pmod{\pi}.
$$
Taking into account the last coordinate $c$, we conclude that the reduction of $(x,c)$ is supported on
$$
\bigl(\{\sigma'(1),\ldots,\sigma'(j)\}\setminus\{b\}\bigr)\cup\{t\}
=\{\sigma(1),\ldots,\sigma(j)\}.
$$
Thus the reduction of $F_j\cap\mathcal O^t$ is contained in the coordinate subspace indexed by $\{\sigma(1),\ldots,\sigma(j)\}$. Since both subspaces have dimension $j$, they coincide.

Finally, for $j=t$, we have $F_t=K^t$ by the invertibility of $T$. This proves condition (2).

\smallskip\noindent\emph{Verification of condition (3).}
Taking the transpose of $T$, we obtain
$$
T^{\mathsf T}=
\begin{pmatrix}
\pi(T')^{\mathsf T} & (T')^{\mathsf T}u\\
v^{\mathsf T}(T')^{\mathsf T} & q
\end{pmatrix}.
$$
Since $v$ was constructed from $\tau$ and $(T')^{\mathsf T}$ in exactly the same way as $u$ was constructed from $\sigma$ and $T'$, the preceding argument applied to $T^{\mathsf T}$ proves condition (3).

\smallskip\noindent\emph{The symmetric case.}
Suppose that $\sigma=\tau$. Then $\sigma'=\tau'$, and by the induction hypothesis we may choose $T'$ to be symmetric. In this case, the conditions imposed on $u$ and $v$ coincide, so we may take $v=u$. The resulting matrix
$$
T=
\begin{pmatrix}
\pi T' & T'u\\
u^{\mathsf T}T' & q
\end{pmatrix}
$$
is symmetric. This completes the induction.
\end{proof}

We have now constructed all the ingredients needed for the lifting problem. In the next section, we explain how to combine the subspaces and linear functionals constructed in Lemma~\ref{lem_path} with the matrix constructed in Lemma~\ref{matrix_lem} to obtain a single $K$-subspace whose lattice intersections recover the prescribed coordinate sequence.

\section{The optimal bound for the general linear group}\label{GLn_optimal_bound}

We now apply Lemmas~\ref{lem_path} and~\ref{matrix_lem} to establish the optimal ramification bound for the standard Iwahori local model for $\mathrm{GL}_n$.

\begin{thm}\label{GLn_Iwahori_thm}
Let $\mathcal M$ be the standard Iwahori local model for $\mathrm{GL}_n$ associated with the cocharacter $\mu=(1^r,0^{n-r})$. For $0<r<n$, the reduction map
$$
\mathcal M(\mathcal O)\longrightarrow\mathcal M(k)
$$
is surjective if and only if
$$
e\geq\max\{r,n-r\}+1.
$$
For $r=0$ or $r=n$, the unique point of $\mathcal M(k)$ lifts over every $\mathcal O$.
\end{thm}

\subsection{Cutting a strand and constructing the lift}

We first prove the sufficiency of the bound in Theorem~\ref{GLn_Iwahori_thm}. Assume that $0<r<n$ and $e\geq\max\{r,n-r\}+1$. By Lemmas~\ref{orbit_one_point} and~\ref{GLn_subspace_version_lifting}, it suffices to construct, for each standard coordinate representative with coordinate sequence $(S_0,\ldots,S_n)$, an $r$-dimensional $K$-subspace $W\subset\Lambda_n\otimes K$ whose lattice intersections recover this sequence. By the discussion at the beginning of \S\ref{path_section}, we may further assume that the coordinate sequence corresponds to a single strand $\mathcal S$ of rank $r$ with support $\{1,\ldots,n\}$.

We retain the notation of \S\ref{path_section}. Removing the arrows joining $\{1,\ldots,r\}$ and $\{r+1,\ldots,n\}$ decomposes $\mathcal S$ into the small paths $P_1,\ldots,P_t$ and the large paths $Q_1,\ldots,Q_t$, numbered in increasing and decreasing order of their last vertices, respectively. Recall that the permutations $\sigma$ and $\tau$ are determined by the arrows
$$
\begin{aligned}
\operatorname{last}(P_\ell)&\longrightarrow\operatorname{first}(Q_{\sigma(\ell)}),\\
\operatorname{last}(Q_q)&\longrightarrow\operatorname{first}(P_{\tau(q)}),
\end{aligned}
$$
where $\operatorname{first}$ and $\operatorname{last}$ denote the first and last vertices of a path, respectively.

\smallskip\noindent\emph{Counting the ascending and descending arrows.}
As in Lemma~\ref{lem_path}, we count ascending and descending arrows on the small paths with respect to the order $1,\ldots,r$ and on the large paths with respect to the order $n,\ldots,r+1$. In particular, an ascending arrow on a large path is a descending arrow of the original strand, and vice versa.

Let $A$ be the largest number of ascending arrows among all the small and large paths. We claim that for every path with $\beta$ descending arrows,
\refstepcounter{equation}\label{eq_gl_budget}
$$
t+A+\beta\leq\max\{r,n-r\}.
\leqno\textup{(\theequation)}
$$

To see this, recall that $S_0$ consists of the targets of the descending arrows of $\mathcal S$ in the original order. Since every arrow from a large path to a small path is descending, the targets of the ascending arrows on the small paths are precisely the elements of $\{1,\ldots,r\}\setminus S_0$. Similarly, since every arrow from a small path to a large path is ascending, the targets of the ascending arrows on the large paths with respect to the reverse order are precisely the elements of $S_0\cap\{r+1,\ldots,n\}$.

Since $|S_0|=r$, we have
$$
|\{1,\ldots,r\}\setminus S_0|
=r-|S_0\cap\{1,\ldots,r\}|
=|S_0\cap\{r+1,\ldots,n\}|.
$$
Thus the total number of ascending arrows on the small paths is equal to that on the large paths, each counted with respect to its prescribed order. This equality explains our choice of the cut at $r$.

In particular, the total number of ascending arrows on either side of the cut is at least $A$. Since the $t$ small paths have $r-t$ arrows in total and the $t$ large paths have $n-r-t$ arrows in total, for any path with $\beta$ descending arrows we obtain
$$
A+\beta\leq
\begin{cases}
r-t, & \text{if the path is small},\\
n-r-t, & \text{if the path is large}.
\end{cases}
$$
This proves~\eqref{eq_gl_budget}.

In particular, our assumption on the ramification index gives
$$
e-A-\beta-t\geq1
$$
for every small or large path. This inequality will be essential when verifying the prescribed reductions.

\smallskip\noindent\emph{Applying Lemma~\ref{lem_path}.}
Since each path has at most $\max\{r,n-r\}$ vertices, our assumption on $e$ allows us to apply Lemma~\ref{lem_path} to every path. For each small path $P_\ell$, we obtain a subspace and a linear functional
$$
V_{P_\ell}\subset K^{P_\ell},\qquad
\eta_{P_\ell}\colon K^{P_\ell}\longrightarrow K.
$$
For each large path $Q_q$, we apply the same lemma in the dual space, as in Example~\ref{path_construction_example}, and obtain
$$
V_{Q_q}\subset (K^{Q_q})^\vee,\qquad
\eta_{Q_q}\colon (K^{Q_q})^\vee\longrightarrow K.
$$

Since $K^{Q_q}$ is canonically isomorphic to its double dual, we may regard $\eta_{Q_q}$ as a vector in $K^{Q_q}$. More explicitly, under this identification,
$$
\eta_{Q_q}=\sum_{h\in Q_q}\eta_{Q_q}(v_h^\vee)v_h
$$
and
$$
y(\eta_{Q_q})=\eta_{Q_q}(y)
\qquad\text{for every }y\in(K^{Q_q})^\vee.
$$
By condition~(1) of Lemma~\ref{lem_path}, the coefficients of this vector belong to $\mathcal O$, and its reduction modulo $\pi$ is the coordinate vector corresponding to the first vertex of $Q_q$. For instance, the linear functional $\eta_Q$ in Example~\ref{path_construction_example} corresponds to the vector $v_4-\pi v_6$.

\smallskip\noindent\emph{Joining the paths.}
Choose a matrix $T$ as in Lemma~\ref{matrix_lem} for the permutations $\sigma$ and $\tau$. Since the small and large paths partition the vertices of $\mathcal S$, every vector in $\Lambda_n\otimes K$ can be written uniquely as
$$
\sum_{\ell=1}^t x_\ell+\sum_{q=1}^t z_q,
\qquad
x_\ell\in K^{P_\ell},\quad z_q\in K^{Q_q}.
$$

We define $W$ to consist of all such vectors with $x_\ell\in V_{P_\ell}$ for every $\ell$ and satisfying, for each $1\leq q\leq t$,
\refstepcounter{equation}\label{eq_gl_glue}
$$
y(z_q)=\pi^A\left(\sum_{\ell=1}^t T_{q\ell}\eta_{P_\ell}(x_\ell)\right)\eta_{Q_q}(y)
\qquad\text{for every }y\in V_{Q_q}.
\leqno\textup{(\theequation)}
$$

We explain how to construct the vectors in $W$ explicitly. Fix $x_\ell\in V_{P_\ell}$ for each $\ell$. Applying the matrix $\pi^A T$ to the column vector
$$
\begin{pmatrix}
\eta_{P_1}(x_1)\\
\vdots\\
\eta_{P_t}(x_t)
\end{pmatrix}
$$
gives $t$ scalars, which we take as the coefficients of the vectors $\eta_{Q_1},\ldots,\eta_{Q_t}$, respectively. Thus one solution of~\eqref{eq_gl_glue} is given by
$$
z_q=\pi^A\left(\sum_{\ell=1}^t T_{q\ell}\eta_{P_\ell}(x_\ell)\right)\eta_{Q_q}
\qquad(1\leq q\leq t).
$$
Moreover, we may add to each $z_q$ any vector in the annihilator
$$
V_{Q_q}^\perp=\{z\in K^{Q_q}\mid y(z)=0\text{ for every }y\in V_{Q_q}\},
$$
and all solutions of~\eqref{eq_gl_glue} are obtained in this way.

We first check that $W$ has the required dimension. At the beginning of the original lattice chain, the prescribed indices on $P_\ell$ are $S_0\cap P_\ell$. At the beginning of the reversed dual lattice chain, the prescribed indices on $Q_q$ are $Q_q\setminus S_n=Q_q\setminus S_0$. Hence Lemma~\ref{lem_path} gives
$$
\dim_K V_{P_\ell}=|S_0\cap P_\ell|,
\qquad
\dim_K V_{Q_q}=|Q_q\setminus S_0|.
$$
In particular,
$$
\dim_K V_{Q_q}^\perp
=|Q_q|-\dim_K V_{Q_q}
=|S_0\cap Q_q|.
$$
It follows from the construction of $W$ that
$$
\begin{aligned}
\dim_K W
&=\sum_{\ell=1}^t\dim_K V_{P_\ell}
+\sum_{q=1}^t\dim_K V_{Q_q}^\perp\\
&=\sum_{\ell=1}^t|S_0\cap P_\ell|
+\sum_{q=1}^t|S_0\cap Q_q|\\
&=|S_0|=r.
\end{aligned}
$$

\subsection{Verification at the lattices}

We now show that the image of $W\cap(\Lambda_i\otimes\mathcal O)$ in $\Lambda_i\otimes k$ is the coordinate subspace indexed by $S_i$ for every $0\leq i\leq n$.

\smallskip\noindent\emph{The steps $0\leq i\leq r$.}
Fix $0\leq i\leq r$ and let $j$ be the number of small paths whose last vertices are at most $i$. By our numbering, these are precisely $P_1,\ldots,P_j$. Since no vertex of a large path has yet been removed, the indices of $S_i$ on the large paths are precisely the elements of $S_0\cap\{r+1,\ldots,n\}$ together with the first vertices of
$$
Q_{\sigma(1)},\ldots,Q_{\sigma(j)}.
$$
We construct lifts of the prescribed coordinate vectors in three steps.

\smallskip\noindent\emph{(1) The coordinates on the small paths.}
Suppose first that $\ell>j$. Since the last vertex of $P_\ell$ has not yet been processed, condition~(2) of Lemma~\ref{lem_path} implies that the reduction of
$$
V_{P_\ell}\cap(\Lambda_i\otimes\mathcal O)
$$
is the coordinate subspace indexed by $S_i\cap P_\ell$. Moreover, for every $x_\ell$ in this intersection, we have
$$
\eta_{P_\ell}(x_\ell)\in p\pi^{-A}\mathcal O,
$$
since $P_\ell$ has at most $A$ ascending arrows.

Taking all other small path components to be zero, we obtain a vector in $W$ by choosing
$$
z_q=\pi^A T_{q\ell}\eta_{P_\ell}(x_\ell)\eta_{Q_q}
\qquad(1\leq q\leq t).
$$
By condition~(1) of Lemma~\ref{matrix_lem}, we have $T_{q\ell}\in\pi\mathcal O$. Since $\eta_{Q_q}\in\mathcal O^{Q_q}$, it follows that
$$
z_q\in\pi^A\pi p\pi^{-A}\mathcal O^{Q_q}
=p\pi\mathcal O^{Q_q}.
$$
On the other hand, since $i\leq r$, we have
$$
K^{Q_q}\cap(\Lambda_i\otimes\mathcal O)=p\mathcal O^{Q_q}.
$$
Consequently, every $z_q$ vanishes upon reduction, and the vector
$$
x_\ell+\sum_{q=1}^t z_q\in W\cap(\Lambda_i\otimes\mathcal O)
$$
has the same reduction as $x_\ell$.

Suppose next that $\ell\leq j$. Since the last vertex of $P_\ell$ has already been processed, condition~(3) of Lemma~\ref{lem_path} gives the prescribed coordinates on $P_\ell$ from the reduction of
$$
\ker(\eta_{P_\ell}|_{V_{P_\ell}})\cap(\Lambda_i\otimes\mathcal O).
$$
For every $x_\ell$ in this intersection, we have $\eta_{P_\ell}(x_\ell)=0$. Thus~\eqref{eq_gl_glue} is satisfied by taking all other components equal to zero. In particular, $x_\ell$ itself belongs to $W\cap(\Lambda_i\otimes\mathcal O)$.

This accounts for all the coordinates of $S_i$ belonging to the small paths.

\smallskip\noindent\emph{(2) The initial coordinates on the large paths.}
By the last assertion of Lemma~\ref{lem_path}, the reduction of
$$
V_{Q_q}\cap(\mathcal O^{Q_q})^\vee
$$
is the coordinate subspace indexed by $Q_q\setminus S_0$. Since this intersection is a direct summand of $(\mathcal O^{Q_q})^\vee$, taking its annihilator commutes with reduction modulo $\pi$. Therefore, the reduction of
$$
V_{Q_q}^\perp\cap\mathcal O^{Q_q}
$$
is the coordinate subspace indexed by $S_0\cap Q_q$.

For every $z\in V_{Q_q}^\perp\cap\mathcal O^{Q_q}$, the vector $pz$ supported on $Q_q$ satisfies~\eqref{eq_gl_glue} with all the other components equal to zero. Moreover, since $i\leq r$, we have
$$
pz\in W\cap(\Lambda_i\otimes\mathcal O).
$$
With respect to the basis $(pv_h)_{h\in Q_q}$, the coordinates of $pz$ are precisely those of $z$ with respect to $(v_h)_{h\in Q_q}$. We thus recover all the initial coordinates on the large paths.

\smallskip\noindent\emph{(3) The additional coordinates on the large paths.}
Fix $q\in\{\sigma(1),\ldots,\sigma(j)\}$. We wish to construct a vector in $W\cap(\Lambda_i\otimes\mathcal O)$ whose reduction is the coordinate vector corresponding to the first vertex of $Q_q$.

By condition~(2) of Lemma~\ref{matrix_lem}, the reduction of $F_j\cap\mathcal O^t$ contains the $q$-th standard basis vector of $k^t$. Since $F_j$ is spanned by the first $j$ columns of $T$, we may choose a column vector
$$
d=(d_1,\ldots,d_t)^{\mathsf T}\in K^t
$$
such that $d_\ell=0$ for every $\ell>j$ and $Td\in\mathcal O^t$ reduces to the $q$-th standard basis vector. Moreover, condition~(1) of Lemma~\ref{matrix_lem} gives
$$
\pi^td=(\pi^tT^{-1})(Td)\in\mathcal O^t.
$$
In particular, $v_\pi(d_\ell)\geq-t$ for every $\ell$.

For each $1\leq\ell\leq j$, let $\beta_\ell$ be the number of descending arrows of $P_\ell$. Since the last vertex of $P_\ell$ has already been processed, condition~(3) of Lemma~\ref{lem_path} provides a vector
$$
x_\ell^0\in V_{P_\ell}\cap(\Lambda_i\otimes\mathcal O)
\qquad\text{such that}\qquad
\eta_{P_\ell}(x_\ell^0)=\pi^{\beta_\ell}.
$$
We take
\refstepcounter{equation}\label{eq_gl_witness}
$$
x_\ell=
\begin{cases}
p\pi^{-A-\beta_\ell}d_\ell x_\ell^0, & \ell\leq j,\\
0, & \ell>j,
\end{cases}
\qquad
z_h=p(Td)_h\eta_{Q_h}\quad(1\leq h\leq t).
\leqno\textup{(\theequation)}
$$
Then
$$
\eta_{P_\ell}(x_\ell)=p\pi^{-A}d_\ell
\qquad(1\leq\ell\leq t).
$$
Consequently,
$$
\pi^A\sum_{\ell=1}^t T_{h\ell}\eta_{P_\ell}(x_\ell)
=p\sum_{\ell=1}^t T_{h\ell}d_\ell
=p(Td)_h.
$$
Thus~\eqref{eq_gl_glue} is satisfied, and the resulting vector belongs to $W$.

We now check its reduction. For every $\ell\leq j$, we have
$$
\begin{aligned}
v_\pi(p\pi^{-A-\beta_\ell}d_\ell)
&=e-A-\beta_\ell+v_\pi(d_\ell)\\
&\geq e-A-\beta_\ell-t\\
&\geq1,
\end{aligned}
$$
where the last inequality follows from~\eqref{eq_gl_budget} and our assumption on $e$. Hence
$$
x_\ell\in\pi(\Lambda_i\otimes\mathcal O)
$$
for every $\ell$, so all the small path components vanish upon reduction.

On the large paths, since $Td\in\mathcal O^t$ and $\eta_{Q_h}\in\mathcal O^{Q_h}$, we have
$$
z_h=p(Td)_h\eta_{Q_h}\in p\mathcal O^{Q_h}.
$$
With respect to the basis $(pv_k)_{k\in Q_h}$, the coordinates of $z_h$ are those of $(Td)_h\eta_{Q_h}$ with respect to $(v_k)_{k\in Q_h}$. Since $Td$ reduces to the $q$-th standard basis vector, all the components with $h\neq q$ vanish upon reduction. For $h=q$, condition~(1) of Lemma~\ref{lem_path} implies that the reduction of $\eta_{Q_q}$ is the coordinate vector corresponding to the first vertex of $Q_q$. This is precisely the additional coordinate that we wish to recover.

Combining (1), (2) and (3), we have constructed lifts of all $r$ coordinate vectors indexed by $S_i$. Since $W\cap(\Lambda_i\otimes\mathcal O)$ is a direct summand of rank $r$, these vectors span its reduction. This proves the assertion for $0\leq i\leq r$.

\smallskip\noindent\emph{The steps $r\leq i\leq n$.}
We show that the preceding argument applies to the annihilator $W^\perp$ in the reversed dual lattice chain.

We first describe $W^\perp$ explicitly. Write a linear functional on $\Lambda_n\otimes K$ as
$$
\sum_{q=1}^t y_q+\sum_{\ell=1}^t\xi_\ell,
\qquad
y_q\in(K^{Q_q})^\vee,\quad
\xi_\ell\in(K^{P_\ell})^\vee.
$$
It belongs to $W^\perp$ precisely when
$$
\sum_{q=1}^t y_q(z_q)+\sum_{\ell=1}^t\xi_\ell(x_\ell)=0
$$
for every vector $\sum_{\ell=1}^t x_\ell+\sum_{q=1}^t z_q\in W$.

Taking all $x_\ell=0$ and varying each $z_q$ independently in $V_{Q_q}^\perp$, we see that
$$
y_q\in(V_{Q_q}^\perp)^\perp=V_{Q_q}
\qquad(1\leq q\leq t).
$$
We may therefore apply~\eqref{eq_gl_glue} to each $y_q$ and obtain
$$
\sum_{\ell=1}^t\xi_\ell(x_\ell)
=-\pi^A\sum_{q=1}^t\sum_{\ell=1}^t
T_{q\ell}\eta_{P_\ell}(x_\ell)\eta_{Q_q}(y_q).
$$
Since the $x_\ell$ vary independently in $V_{P_\ell}$, this is equivalent to
$$
\xi_\ell(x)
=-\pi^A\left(\sum_{q=1}^t T_{q\ell}\eta_{Q_q}(y_q)\right)\eta_{P_\ell}(x)
\qquad\text{for every }x\in V_{P_\ell},
$$
for each $1\leq\ell\leq t$.

Comparing this expression with~\eqref{eq_gl_glue}, we see that $W^\perp$ is given by exactly the same construction as $W$, with the roles of the small and large paths interchanged and the matrix $T$ replaced by $-T^{\mathsf T}$.

As in Example~\ref{path_construction_example}, we consider the perfect pairing
$$
(\Lambda_i\otimes\mathcal O)\times p(\Lambda_i\otimes\mathcal O)^\vee
\longrightarrow\mathcal O,\qquad
(w,f)\longmapsto\frac{f(w)}{p}.
$$
Recall that
$$
p(\Lambda_i\otimes\mathcal O)^\vee
=\bigoplus_{h\leq i}\mathcal O pv_h^\vee
\oplus\bigoplus_{h>i}\mathcal O v_h^\vee.
$$
Thus, as $i$ decreases from $n$ to $r$, the vertices are processed in the order $n,\ldots,r+1$, and the prescribed coordinate sets are the complements of $S_n,\ldots,S_r$.

Fix $r\leq i\leq n$ and let $j$ be the number of large paths whose last vertices are strictly greater than $i$. By our numbering, these are precisely $Q_1,\ldots,Q_j$. We may now repeat the three steps of the preceding argument.

First, the coordinates on the large paths are recovered from the lattice intersections of $V_{Q_q}$ for $q>j$ and of $\ker(\eta_{Q_q}|_{V_{Q_q}})$ for $q\leq j$.

Second, the annihilators of the subspaces $V_{P_\ell}$ in $(K^{P_\ell})^\vee$ supply the initial coordinates on the small paths in the reversed dual lattice chain, namely those indexed by $P_\ell\setminus S_0$.

Finally, the additional coordinates on the small paths are the first vertices of
$$
P_{\tau(1)},\ldots,P_{\tau(j)}.
$$
By condition~(3) of Lemma~\ref{matrix_lem}, these are precisely the coordinates prescribed by the subspace spanned by the first $j$ columns of $-T^{\mathsf T}$. The construction in~\eqref{eq_gl_witness} applies with the roles of the small and large paths interchanged. Indeed, we have
$$
-T^{\mathsf T}\in\pi M_t(\mathcal O),\qquad
\pi^t(-T^{\mathsf T})^{-1}\in M_t(\mathcal O),
$$
and the estimate~\eqref{eq_gl_budget} holds equally for the number of descending arrows of each large path with respect to the order $n,\ldots,r+1$. Hence the same valuation estimates apply.

We conclude that the reduction of
$$
W^\perp\cap p(\Lambda_i\otimes\mathcal O)^\vee
$$
is the coordinate subspace indexed by $\{1,\ldots,n\}\setminus S_i$. Under the above perfect pairing, the annihilator of $W^\perp\cap p(\Lambda_i\otimes\mathcal O)^\vee$ in $\Lambda_i\otimes\mathcal O$ is precisely
$$
W\cap(\Lambda_i\otimes\mathcal O).
$$
Since taking the annihilator commutes with reduction modulo $\pi$, the latter intersection reduces to the coordinate subspace indexed by $S_i$.

This proves that $W$ has the prescribed reductions at every step of the lattice chain. Taking direct sums over the strands and applying Lemmas~\ref{GLn_subspace_version_lifting} and~\ref{orbit_one_point} completes the proof of the sufficiency of the bound in Theorem~\ref{GLn_Iwahori_thm}.

We conclude this subsection by returning to Example~\ref{path_construction_example}. Having constructed the subspaces and linear functionals associated with the two paths separately, we now explain how to join them using~\eqref{eq_gl_glue} and verify the prescribed lattice intersections explicitly.

\begin{ex}\label{GLn_six_vertices_example}
Recall that the strand
$$
1\longrightarrow3\longrightarrow2\longrightarrow4\longrightarrow6\longrightarrow5\longrightarrow1
$$
has rank $3$ and decomposes into the small path $P$ and the large path $Q$
$$
P\colon 1\longrightarrow3\longrightarrow2,\qquad
Q\colon 4\longrightarrow6\longrightarrow5.
$$
The two arrows removed in this decomposition are $2\to4$ and $5\to1$. We assume that $e\geq4$, as in Theorem~\ref{GLn_Iwahori_thm} for $n=6$ and $r=3$.

\smallskip\noindent\emph{Construction of $W$.}
Each path has one ascending and one descending arrow with respect to its corresponding order. Thus $A=1$. Since there is only one small path and one large path, we have $t=1$ and both $\sigma$ and $\tau$ are the identity permutation of $\{1\}$. By the construction in Lemma~\ref{matrix_lem}, we take
$$
T=(\pi).
$$
In particular, $\pi^AT=(\pi^2)$.

Recall from Example~\ref{path_construction_example} that
$$
V_P=Ku_1\oplus Kv_2,\qquad u_1=v_1+\pi v_3,
$$
with the linear functional
$$
\eta_P(x_1v_1+x_2v_2+x_3v_3)=x_1-\pi x_2,
$$
and
$$
V_Q=Ku_4\oplus Ku_6,\qquad
u_4=v_4^\vee+\pi v_5^\vee,\qquad
u_6=v_6^\vee-\pi^2v_5^\vee,
$$
with the linear functional
$$
\eta_Q(y_4v_4^\vee+y_5v_5^\vee+y_6v_6^\vee)=y_4-\pi y_6.
$$

Write
$$
x=x_1u_1+x_2v_2\in V_P,\qquad
z=z_4v_4+z_5v_5+z_6v_6\in K^Q.
$$
By~\eqref{eq_gl_glue}, the vector $x+z$ belongs to $W$ if and only if
$$
y(z)=\pi^2\eta_P(x)\eta_Q(y)
\qquad\text{for every }y\in V_Q.
$$
Since $u_4,u_6$ form a basis of $V_Q$ and
$$
\eta_P(x)=x_1-\pi x_2,\qquad
\eta_Q(u_4)=1,\qquad \eta_Q(u_6)=-\pi,
$$
taking $y=u_4$ and $y=u_6$, respectively, gives
$$
\begin{aligned}
z_4+\pi z_5&=\pi^2(x_1-\pi x_2),\\
z_6-\pi^2z_5&=-\pi^3(x_1-\pi x_2).
\end{aligned}
$$
Solving for $z_4$ and $z_6$, we obtain
$$
z=\pi^2(x_1-\pi x_2)(v_4-\pi v_6)
+z_5(v_5-\pi v_4+\pi^2v_6).
$$
Here $v_4-\pi v_6$ represents $\eta_Q$ under the canonical identification of $K^Q$ with its double dual, while
$$
V_Q^\perp=K(v_5-\pi v_4+\pi^2v_6).
$$
Collecting the coefficients of the three free parameters $x_1,x_2,z_5$ in $x+z$, we obtain
$$
W=Kw_1\oplus Kw_2\oplus Kw_5,
$$
where
$$
\begin{aligned}
w_1&=v_1+\pi v_3+\pi^2v_4-\pi^3v_6,\\
w_2&=v_2-\pi^3v_4+\pi^4v_6,\\
w_5&=v_5-\pi v_4+\pi^2v_6.
\end{aligned}
$$

\smallskip\noindent\emph{Verification of the lattice intersections.}
Recall from Example~\ref{path_construction_example} that $\ker(\eta_P|_{V_P})$ is spanned by
$$
w_P=\pi v_1+v_2+\pi^2v_3.
$$
Notice that
$$
w_P=\pi w_1+w_2\in W.
$$
In particular, the contributions of the large path cancel in this linear combination, as predicted by the construction of $W$.

The following table gives an $\mathcal O$-basis of $W\cap(\Lambda_i\otimes\mathcal O)$ at each step. The vectors in each row reduce to the coordinate vectors indexed by $S_i$ in the order indicated.
$$
\begin{array}{c|c@{\qquad}c@{\qquad}c|c}
i & \multicolumn{3}{c|}{\text{Basis of }W\cap(\Lambda_i\otimes\mathcal O)} & S_i\\ \hline
0 & pw_1 & pw_2 & pw_5 & \{1,2,5\}\\
1 & pw_2 & (p/\pi)w_1 & pw_5 & \{2,3,5\}\\
2 & (p/\pi^2)w_P & -(p/\pi^3)w_2 & pw_5 & \{3,4,5\}\\
3 & w_P & -(p/\pi^3)w_2 & pw_5 & \{2,4,5\}\\
4 & w_P & pw_5 & -(p/\pi^3)w_1 & \{2,5,6\}\\
5 & w_1+\pi w_5 & w_P & -(p/\pi^3)w_1 & \{1,2,6\}\\
6 & w_1 & w_2 & w_5 & \{1,2,5\}
\end{array}
$$

We verify the entries of the table. Throughout the calculation, we use the fact that
$$
\frac{p}{\pi},\quad \frac{p}{\pi^2},\quad \frac{p}{\pi^3}\in\pi\mathcal O
$$
by our assumption that $e\geq4$.

At step $0$, the lattice has basis $pv_1,\ldots,pv_6$. It follows immediately from the expressions for $w_1,w_2,w_5$ that the reductions of $pw_1,pw_2,pw_5$ give the indices $1,2,5$, respectively.

At step $1$, we have
$$
\frac p\pi w_1
=\frac p\pi v_1+pv_3+\pi pv_4-\pi^2pv_6.
$$
Thus $(p/\pi)w_1$ reduces to the coordinate vector of index $3$, while $pw_2$ and $pw_5$ retain the indices $2$ and $5$, respectively. This realizes the replacement $1\to3$.

At step $2$, the last vertex of $P$ is removed. As in Example~\ref{path_construction_example}, the vector
$$
\frac p{\pi^2}w_P
=\frac p\pi v_1+\frac p{\pi^2}v_2+pv_3
$$
recovers the remaining coordinate $3$ on $P$. To obtain the additional coordinate $4$ on $Q$, we apply~\eqref{eq_gl_witness}. Since $T=(\pi)$, we may take $d=\pi^{-1}$. Moreover, $A=\beta=1$ and we may take $x^0=-v_2$, since $\eta_P(-v_2)=\pi$. Hence~\eqref{eq_gl_witness} gives the vector
$$
\begin{aligned}
-\frac p{\pi^3}v_2+p(v_4-\pi v_6)
&=-\frac p{\pi^3}w_2\\
&=-\frac p{\pi^3}v_2+pv_4-\pi pv_6.
\end{aligned}
$$
Its reduction is precisely the coordinate vector of index $4$. Together with $pw_5$, we recover $\{3,4,5\}$. This realizes the first of the two removed arrows, namely $2\to4$.

At step $3$, the lattice has basis $v_1,v_2,v_3,pv_4,pv_5,pv_6$. The vector
$$
w_P=\pi v_1+v_2+\pi^2v_3
$$
now reduces to the coordinate vector of index $2$, while $-(p/\pi^3)w_2$ and $pw_5$ retain the indices $4$ and $5$. Thus we recover $\{2,4,5\}$.

At step $4$, we have
$$
-\frac p{\pi^3}w_1
=-\frac p{\pi^3}v_1-\frac p{\pi^2}v_3-\frac p\pi v_4+pv_6.
$$
Since the fourth basis vector is now $v_4$, this vector reduces to the coordinate vector of index $6$. The vectors $w_P$ and $pw_5$ retain the indices $2$ and $5$, respectively. Thus we recover $\{2,5,6\}$.

At step $5$, the last vertex of $Q$ is replaced by the first vertex of $P$. To recover the index $1$, we use the freedom to add a multiple of $w_5\in V_Q^\perp$ to $w_1$. Indeed,
$$
\begin{aligned}
w_1+\pi w_5
&=v_1+\pi v_3+\pi^2v_4-\pi^3v_6
+\pi(v_5-\pi v_4+\pi^2v_6)\\
&=v_1+\pi v_3+\pi v_5.
\end{aligned}
$$
The contributions at $v_4$ and $v_6$ cancel, and the resulting vector reduces to the coordinate vector of index $1$ since the fifth basis vector is now $v_5$. Together with $w_P$ and $-(p/\pi^3)w_1$, we recover $\{1,2,6\}$. This realizes the second of the two removed arrows, namely $5\to1$.

Finally, at step $6$, the lattice has basis $v_1,\ldots,v_6$, and the reductions of $w_1,w_2,w_5$ give the initial indices $1,2,5$, respectively.

At each step, the three displayed vectors belong to $W\cap(\Lambda_i\otimes\mathcal O)$ and have linearly independent reductions. Since this intersection is a direct summand of rank $3$, they form an $\mathcal O$-basis. Thus the single subspace $W$ recovers the entire coordinate sequence of the original strand.
\end{ex}

\subsection{Pl\"ucker valuations and optimality}

It remains to prove the necessity of the ramification bound in Theorem~\ref{GLn_Iwahori_thm}. In~\cite[Remark~4.7]{LiUniform}, the author obtained the lower bound $\max\{r,n-r\}+1$ for the uniform ramification bound by considering a rank-one strand together with singleton strands and applying the duality between the rank-$r$ and rank-$(n-r)$ local models. Here we show that the same bound is already attained by a single strand of rank $r$ with support $\{1,\ldots,n\}$.

We begin by recalling the inequalities on the valuations of Pl\"ucker coordinates established in~\cite[Proposition~4.4]{LiUniform}. We include the proof in a slightly more general formulation, since we shall also use these inequalities at parahoric level.

Write $[i]=\{1,\ldots,i\}$, with $[0]=\varnothing$. Let $W\subset\Lambda_n\otimes K$ be an $r$-dimensional $K$-subspace. Choose a basis of $W$ and write its vectors as the columns of a matrix with respect to the ambient basis $v_1,\ldots,v_n$. For every $r$-element subset $H\subset[n]$, denote by $\Delta_H(W)$ the determinant of the submatrix formed by the rows indexed by $H$, taken in increasing order, and put
$$
z_H=v_\pi(\Delta_H(W)).
$$
A change of basis of $W$ adds the same constant to all finite $z_H$, so the inequalities below are independent of the choice of basis.

\begin{prop}\label{prop_minors}
Fix $0\leq i\leq n$. Suppose that the image of $W\cap(\Lambda_i\otimes\mathcal O)$ in $\Lambda_i\otimes k$ is the coordinate subspace indexed by an $r$-element subset $S_i\subset[n]$. Then $\Delta_{S_i}(W)\neq0$. Moreover, for every $r$-element subset $H\subset[n]$, we have
$$
z_H+e|H\cap[i]|
\geq z_{S_i}+e|S_i\cap[i]|+|S_i\setminus H|.
$$
\end{prop}

\begin{proof}
Choose an $\mathcal O$-basis of $W\cap(\Lambda_i\otimes\mathcal O)$ and write its vectors as the columns of a matrix with respect to the lattice basis
$$
v_1,\ldots,v_i,pv_{i+1},\ldots,pv_n.
$$
By assumption, the reduction of this matrix has column space equal to the coordinate subspace indexed by $S_i$. Thus the submatrix formed by the rows indexed by $S_i$ is invertible over $\mathcal O$, and every entry in a row outside $S_i$ belongs to $\pi\mathcal O$. In particular, $\Delta_{S_i}(W)\neq0$.

Since $H$ and $S_i$ have the same cardinality, exactly $|H\setminus S_i|=|S_i\setminus H|$ rows of the submatrix indexed by $H$ lie outside $S_i$. Factoring $\pi$ out of each of these rows, we see that the valuation of the minor indexed by $H$ exceeds that of the minor indexed by $S_i$ by at least $|S_i\setminus H|$.

It remains to express this comparison in terms of the Pl\"ucker coordinates with respect to the ambient basis. Passing from the ambient basis to the lattice basis divides the $j$-th row by $p$ for every $j>i$. Since a change of basis of $W$ contributes the same amount to the valuations of both minors, we obtain
$$
z_H-e|H\setminus[i]|
\geq z_{S_i}-e|S_i\setminus[i]|+|S_i\setminus H|.
$$
Using
$$
|H\setminus[i]|=r-|H\cap[i]|,\qquad
|S_i\setminus[i]|=r-|S_i\cap[i]|,
$$
we obtain the desired inequality.
\end{proof}

Notice that the proof of Proposition~\ref{prop_minors} uses only the prescribed reduction at the $i$-th lattice. In particular, the same inequality applies to each of the lattices occurring in a partial lattice chain at parahoric level.

Suppose that the prescribed reductions at steps $i$ and $j$ are indexed by $S_i$ and $S_j$, respectively. Applying Proposition~\ref{prop_minors} at step $i$ with $H=S_j$, we obtain
$$
z_{S_j}-z_{S_i}
+e\bigl(|S_j\cap[i]|-|S_i\cap[i]|\bigr)
\geq|S_i\setminus S_j|.
$$
Following~\cite[Corollary~4.5]{LiUniform}, we may choose a sequence of such comparisons cyclically so that the valuations of the Pl\"ucker coordinates cancel upon summation. This gives a lower bound for the ramification index depending only on the prescribed coordinate sets.

For instance, consider a single nontrivial strand $\mathcal S$ with $s$ vertices and rank $r_{\mathcal S}$. As explained after~\cite[Corollary~4.5]{LiUniform}, comparing consecutive coordinate sets in both directions gives the necessary bound
$$
e\geq\left\lceil\frac{s}{\min\{r_{\mathcal S},s-r_{\mathcal S}\}}\right\rceil.
$$
Indeed, for each replacement $a\to b$, comparing $S_{a-1}$ with $S_a$ at step $a-1$ gives
$$
|S_a\cap[a-1]|-|S_{a-1}\cap[a-1]|
=
\begin{cases}
1, & b<a,\\
0, & b>a.
\end{cases}
$$
Summing over all replacements therefore gives $er_{\mathcal S}\geq s$, since the number of descending arrows is $r_{\mathcal S}$. Reversing the comparisons, namely comparing $S_a$ with $S_{a-1}$ at step $a$, gives $e(s-r_{\mathcal S})\geq s$, since the number of ascending arrows is $s-r_{\mathcal S}$.

When $r_{\mathcal S}=1$ or $r_{\mathcal S}=s-1$, this lower bound agrees with the sufficient bound obtained in the preceding subsection. In general, however, comparing nonconsecutive coordinate sets may give a stronger lower bound. We now use this observation to exhibit a family of strands for which our sufficient bound is optimal.

\begin{proof}[Proof of the necessity in Theorem~\ref{GLn_Iwahori_thm}]
Assume that $0<r<n$ and put $d=n-r$. Consider the strand $\mathcal S$ given by the cycle
$$
1\longrightarrow2\longrightarrow\cdots\longrightarrow d
\longrightarrow n\longrightarrow n-1\longrightarrow\cdots
\longrightarrow d+1\longrightarrow1.
$$
In other words, we first traverse the vertices $1,\ldots,d$ in increasing order and then the vertices $d+1,\ldots,n$ in decreasing order. The initial indices of $\mathcal S$ are precisely $1$ and the elements of $\{d+1,\ldots,n-1\}$. Thus $\mathcal S$ has rank $r$ and determines an $\mathbb F_p$-point of the special fiber.

Let $(S_0,\ldots,S_n)$ be the corresponding coordinate sequence. In particular, we have
$$
S_0=S_n=\{1\}\cup\{d+1,\ldots,n-1\},
\qquad
S_d=\{d+1,\ldots,n\}.
$$
Suppose that this point admits a lift over $\mathcal O$, and let $W$ be the corresponding $r$-dimensional $K$-subspace given by Lemma~\ref{GLn_subspace_version_lifting}. By Proposition~\ref{prop_minors}, all the valuations $z_{S_i}$ are finite.

We first compare the coordinate sets along the sequence
$$
S_0,\ S_1,\ \ldots,\ S_d.
$$
For every $0\leq i<d$, the replacement from $S_i$ to $S_{i+1}$ is given by an ascending arrow. Thus both the index removed and the index inserted are greater than $i$. Consequently,
$$
|S_{i+1}\cap[i]|=|S_i\cap[i]|,\qquad
|S_i\setminus S_{i+1}|=1.
$$
Applying Proposition~\ref{prop_minors} at step $i$ with $H=S_{i+1}$, we obtain
$$
z_{S_{i+1}}\geq z_{S_i}+1.
$$
Summing these inequalities gives
$$
z_{S_d}\geq z_{S_0}+d.
$$

We next compare the coordinate sets in the reverse direction along the sequence
$$
S_n,\ S_{n-1},\ \ldots,\ S_d.
$$
For every $d<i\leq n$, the replacement from $S_{i-1}$ to $S_i$ is given by a descending arrow. Thus both the index removed and the index inserted belong to $[i]$. Consequently,
$$
|S_{i-1}\cap[i]|=|S_i\cap[i]|,\qquad
|S_i\setminus S_{i-1}|=1.
$$
Applying Proposition~\ref{prop_minors} at step $i$ with $H=S_{i-1}$, we obtain
$$
z_{S_{i-1}}\geq z_{S_i}+1.
$$
Summing these inequalities and using $S_n=S_0$, we obtain
$$
z_{S_d}\geq z_{S_n}+n-d=z_{S_0}+r.
$$

Combining the two estimates, we have
$$
z_{S_d}\geq z_{S_0}+\max\{r,n-r\}.
$$
Finally, we compare $S_d$ directly with $S_0$ at step $d$. Since $S_0$ is obtained from $S_d$ by replacing $n$ with $1$, we have
$$
|S_0\cap[d]|=1,\qquad
|S_d\cap[d]|=0,\qquad
|S_d\setminus S_0|=1.
$$
Proposition~\ref{prop_minors} at step $d$ with $H=S_0$ therefore gives
$$
z_{S_0}+e\geq z_{S_d}+1.
$$
It follows that
$$
e\geq z_{S_d}-z_{S_0}+1
\geq\max\{r,n-r\}+1.
$$

Thus, for every $0<r<n$, we have exhibited a single strand of rank $r$ with support $\{1,\ldots,n\}$ whose corresponding $\mathbb F_p$-point admits no lift over any $\mathcal O$ with $e<\max\{r,n-r\}+1$. Together with the sufficiency established in the preceding subsection, this completes the proof of Theorem~\ref{GLn_Iwahori_thm}.
\end{proof}

\subsection{The optimal bound at parahoric level}\label{GLn_parahoric}

By~\cite[Lemma~2.3]{LiUniform}, the bound in Theorem~\ref{GLn_Iwahori_thm} suffices at every parahoric level. We now determine how much this bound can be improved when the parahoric level is fixed.

Recall that a parahoric subgroup of $\mathrm{GL}_n(\mathbb Q_p)$ is the common stabilizer of the individual lattices in a periodic lattice chain (see~\cite[\S3.1.1]{Hai05}). Choosing any lattice in the chain as $\Lambda_n$, we may write one period, in the lattice realization of Section~\ref{lattice_section}, as
$$
p\Lambda_n=\Lambda_{i_0}\subsetneq\Lambda_{i_1}\subsetneq\cdots\subsetneq\Lambda_{i_m}=\Lambda_n,
\qquad 0=i_0<i_1<\cdots<i_m=n.
$$
Indeed, the images of these lattices in $\Lambda_n/p\Lambda_n$ form a partial flag, and it suffices to lift a basis adapted to this flag. Put $I=\{i_0,\ldots,i_{m-1}\}$. Thus $m=|I|$ is the number of transitions in one period of the lattice chain.

For $1\leq a\leq m$, put $B_a=\{i_{a-1}+1,\ldots,i_a\}$ and let
$$
\alpha_{i_{a-1},i_a}=\alpha_{i_a-1}\circ\cdots\circ\alpha_{i_{a-1}}
\colon\Lambda_{i_{a-1}}\longrightarrow\Lambda_{i_a}.
$$
In the original bases, this map multiplies $v_j$ by $p$ for $j\in B_a$ and fixes the remaining basis vectors.

\begin{dfn}\label{local_model_gln_parahoric_def}
The standard parahoric local model $\mathcal M_I$ for $\mathrm{GL}_n$ associated with $\mu=(1^r,0^{n-r})$ and the above lattice chain is the scheme over $\mathbb Z_p$ whose $R$-points, for a $\mathbb Z_p$-algebra $R$, are tuples $(W_{i_0},\ldots,W_{i_m})$ of locally direct summands $W_{i_a}\subset\Lambda_{i_a}\otimes R$ of rank $r$ such that $W_n=W_0$ under the periodic identification and
$$
(\alpha_{i_{a-1},i_a}\otimes 1)(W_{i_{a-1}})\subseteq W_{i_a}
\qquad(1\leq a\leq m).
$$
Equivalently, for each $1\leq a\leq m$, the transition map induces a commutative diagram
$$
\xymatrix@C=6em{
\Lambda_{i_{a-1}}\otimes R \ar[r]^{\alpha_{i_{a-1},i_a}\otimes 1}
& \Lambda_{i_a}\otimes R \\
W_{i_{a-1}}\ar[u] \ar[r] & W_{i_a}\ar[u]
}
$$
in which the vertical arrows are the natural inclusions.
\end{dfn}

For this description, see~\cite{Go} and~\cite[\S2.1]{PRS}, with the same rank convention as in Definition~\ref{local_model_gln_def}. For $m=n$ we recover the Iwahori local model. For $m=1$ the only transition map is multiplication by $p$, so $\mathcal M_I$ is the Grassmannian $\operatorname{Gr}(r,n)$ over $\mathbb Z_p$.

\begin{thm}\label{GLn_parahoric_thm}
Let $\mathcal M_I$ be as in Definition~\ref{local_model_gln_parahoric_def}. For $0<r<n$, the reduction map $\mathcal M_I(\mathcal O)\to\mathcal M_I(k)$ is surjective if and only if
$$
e\geq N(\mathcal M_I)=\min\{m,\max\{r,n-r\}+1\}.
$$
For $r=0$ or $r=n$, the unique point of $\mathcal M_I(k)$ lifts over every $\mathcal O$.
\end{thm}

In particular, for fixed $n$ and $r$, the optimal ramification bound depends on $I$ only through its cardinality.

\begin{proof}
The cases $r=0$ and $r=n$ are immediate. For $m=1$ the assertion follows from the smoothness of the Grassmannian, and for $m=n$ it is precisely Theorem~\ref{GLn_Iwahori_thm}. We may therefore assume that $0<r<n$ and $2\leq m<n$.

We first recall the parahoric analogue of Lemma~\ref{orbit_one_point}. By~\cite[Lemma~2.2]{LiUniform}, it suffices to lift one $k$-point in each orbit of the positive loop Iwahori group on the special fiber of $\mathcal M_I$. As explained in the proof of~\cite[Lemma~2.3]{LiUniform}, each such orbit contains the image of a standard coordinate representative at Iwahori level. Since the map to $\mathcal M_I$ simply forgets the submodules at the omitted steps, this image is again a coordinate point.

The description of coordinate points in Section~\ref{gl_n_strand_section} carries over with $\{a\}$ replaced by $B_a$ at the $a$-th transition. Indeed, upon reduction, $\alpha_{i_{a-1},i_a}$ kills the basis vectors indexed by $B_a$ and fixes all the others. Thus a coordinate point of $\mathcal M_I(k)$ is given by a sequence of $r$-element subsets $S_{i_0},\ldots,S_{i_m}$ of $[n]$ satisfying
$$
S_n=S_0,\qquad S_{i_{a-1}}\setminus B_a\subseteq S_{i_a}
\qquad(1\leq a\leq m).
$$

The analogue of Lemma~\ref{GLn_subspace_version_lifting} for the partial lattice chain follows by the same argument. A lift of this point amounts to an $r$-dimensional $K$-subspace $W\subset\Lambda_n\otimes K$ such that the reduction of $W\cap(\Lambda_{i_a}\otimes\mathcal O)$ is the coordinate subspace indexed by $S_{i_a}$ for every $0\leq a\leq m$. Indeed, under the lattice embeddings the composite transition maps are still inclusions. The submodules of a lift therefore have nested generic fibers of the same dimension, hence a common generic fiber $W$. Since each submodule is saturated in its lattice, it equals the corresponding intersection. Conversely, these intersections are direct summands of rank $r$ and satisfy the required inclusions. Periodicity follows from
$$
W\cap(\Lambda_0\otimes\mathcal O)
=p\bigl(W\cap(\Lambda_n\otimes\mathcal O)\bigr).
$$

\smallskip\noindent\emph{Sufficiency.}
Assume that $e$ satisfies the inequality in the statement of the theorem.
At Iwahori level, Lemma~\ref{strand_sequence_same} associates a unique collection of strands to a coordinate sequence. Whenever the set of indices changes, exactly one index is removed and exactly one is inserted, so the corresponding arrow is uniquely determined. In passing from $S_{i_{a-1}}$ to $S_{i_a}$, several indices may be removed at once, and there may be more than one way to pair them with the indices inserted at the same transition. We shall choose these pairings so that each strand has at most one vertex in each $B_a$. The reason for this choice is that each strand will then have at most $m$ vertices, and the Iwahori bound for a nontrivial strand is at most its number of vertices.

Call the passage from $S_{i_{a-1}}$ to $S_{i_a}$ the $a$-th transition. The key observation underlying Lemma~\ref{strand_sequence_same} still holds. An index $j$ can be removed only at the unique transition $a$ for which $j\in B_a$. By periodicity, every index whose membership changes is inserted once and removed once in a period.

Form a directed graph with vertices $1,\ldots,m$ corresponding to the $m$ transitions. For each index $j$ whose membership changes, draw an edge labeled $j$ from the transition at which $j$ is inserted to the transition at which it is removed. We allow parallel edges. At vertex $a$ the incoming and outgoing edges are labeled by the elements of
$$
S_{i_{a-1}}\setminus S_{i_a}
\qquad\text{and}\qquad
S_{i_a}\setminus S_{i_{a-1}},
$$
respectively. Since these sets have the same cardinality, the indegree and outdegree of each vertex agree. We may therefore partition the edges into simple directed cycles. Indeed, following directed edges until a vertex first recurs produces a simple directed cycle. Removing its edges preserves the equality of the two degrees at every vertex, so we may repeat the procedure.

Each simple directed cycle determines a strand $\mathcal S$ whose vertices are the edge labels of the cycle. If the cycle enters vertex $a$ along the edge labeled $j$ and leaves it along the edge labeled $j'$, we draw the arrow $j\to j'$ in $\mathcal S$. This pairs the removal of $j$ with the insertion of $j'$ at the $a$-th transition. Since the edges labeled by elements of $B_a$ all end at $a$, a simple cycle contains at most one such edge. Thus $\mathcal S$ has at most one vertex in each $B_a$. Distinct cycles may pass through the same transition, but the corresponding strands have disjoint supports.

The rule for the initial indices is the same as in Lemma~\ref{strand_sequence_same}. Indeed, for the arrow $j\to j'$ above, let $j'\in B_{a'}$. Then $j'$ is inserted at transition $a$ and removed at transition $a'$. Hence
$$
j'\in S_0\quad\Longleftrightarrow\quad a'<a
\quad\Longleftrightarrow\quad j'<j.
$$

Adjoin a singleton strand for each index present at every step. We can now apply Lemma~\ref{strand_sequence_same} to the resulting collection of strands to obtain a full Iwahori coordinate sequence. Its initial set is $S_0$. Between steps $i_{a-1}$ and $i_a$, each nontrivial strand contributes at most one replacement, and these replacements take place on disjoint supports. Together they remove precisely the indices in $S_{i_{a-1}}\setminus S_{i_a}$ and insert precisely those in $S_{i_a}\setminus S_{i_{a-1}}$. Thus the full sequence agrees with the given one at every retained step.

We may now proceed strand by strand as in the proof of Theorem~\ref{GLn_Iwahori_thm}. Let $\mathcal S$ be a nontrivial strand with $s$ vertices and rank $r_{\mathcal S}$. Restricting the full lattice chain to its coordinate support, omitting repetitions and relabeling the indices in increasing order gives the standard Iwahori chain for $\mathrm{GL}_s$. Our choice of the strands gives $s\leq m$, and hence
$$
\max\{r_{\mathcal S},s-r_{\mathcal S}\}+1\leq s\leq m.
$$
On the other hand, counting the indices of $\mathcal S$ in $S_0$ and its complement gives $r_{\mathcal S}\leq r$ and $s-r_{\mathcal S}\leq n-r$. It follows that
$$
\max\{r_{\mathcal S},s-r_{\mathcal S}\}+1
\leq\min\{m,\max\{r,n-r\}+1\}\leq e.
$$
Theorem~\ref{GLn_Iwahori_thm} therefore gives a lift on the support of each nontrivial strand. Taking their direct sum, together with $Kv_j$ for each singleton $j$, gives a lift of the full Iwahori coordinate sequence. Forgetting the submodules at the omitted steps gives the desired lift over $\mathcal O$.

\smallskip\noindent\emph{Necessity.}
Put $s=\min\{m,\max\{r,n-r\}+1\}$. As in the proof of necessity in Theorem~\ref{GLn_Iwahori_thm}, we shall construct an $\mathbb F_p$-point for which a cyclic comparison of $s$ Pl\"ucker coordinates forces $e\geq s$. We use the indices $i_1,\ldots,i_s$, one from each of $B_1,\ldots,B_s$.

Here we must consider an arbitrary lift of the given point. Its generic fiber $W$ determines a unique extension of the lift to the full lattice chain by taking $W\cap(\Lambda_i\otimes\mathcal O)$ at the omitted steps. The reductions at these steps need not be coordinate subspaces. However, the proof of Proposition~\ref{prop_minors} uses only the lattice and the prescribed reduction at the step under consideration. Consequently, $z_{S_{i_a}}$ is finite for every $0\leq a\leq m$, and comparing $S_{i_a}$ with $S_{i_b}$ at step $i_a$ gives
$$
z_{S_{i_b}}+e|S_{i_b}\cap[i_a]|
\geq z_{S_{i_a}}+e|S_{i_a}\cap[i_a]|+|S_{i_a}\setminus S_{i_b}|.
$$

Suppose first that $r\leq n-r$. We use a strand of rank one on $\{i_1,\ldots,i_s\}$ and keep the remaining $r-1$ indices fixed. Since $s\leq n-r+1$, we may choose a subset $H\subseteq[n]\setminus\{i_1,\ldots,i_s\}$ of cardinality $r-1$. Set
$$
S_{i_a}=
\begin{cases}
H\cup\{i_{a+1}\},&0\leq a<s,\\
H\cup\{i_1\},&s\leq a\leq m.
\end{cases}
$$
For $1\leq a\leq s$, the only index removed at the $a$-th transition is $i_a\in B_a$, and the sets remain unchanged thereafter. Thus these sets define a coordinate point of $\mathcal M_I(\mathbb F_p)$.

For $0\leq a<s-1$, compare $S_{i_a}$ with $S_{i_{a+1}}$ at step $i_a$. Both exchanged indices $i_{a+1}$ and $i_{a+2}$ are greater than $i_a$, so the preceding inequality gives
$$
z_{S_{i_{a+1}}}\geq z_{S_{i_a}}+1.
$$
At step $i_{s-1}$, passing from $S_{i_{s-1}}$ to $S_0$ replaces $i_s$ by $i_1$. Since $i_1\leq i_{s-1}<i_s$, we obtain
$$
z_{S_0}+e\geq z_{S_{i_{s-1}}}+1.
$$
Adding these $s$ inequalities gives $e\geq s$.

Suppose now that $r>n-r$. We use the corresponding strand of corank one on $\{i_1,\ldots,i_s\}$. Since $s\leq r+1$, we may choose a subset $H\subseteq[n]$ of cardinality $r+1$ containing $i_1,\ldots,i_s$. This time we vary the unique index of $H$ that is absent. Set
$$
S_{i_a}=
\begin{cases}
H\setminus\{i_a\},&1\leq a\leq s,\\
H\setminus\{i_s\},&a=0\ \text{or}\ s<a\leq m.
\end{cases}
$$
Again, the only index removed at the $a$-th transition for $1\leq a\leq s$ is $i_a\in B_a$, and there are no further changes.

We now make the comparisons in the reverse order. For $2\leq a\leq s$, compare $S_{i_a}$ with $S_{i_{a-1}}$ at step $i_a$. Both exchanged indices $i_{a-1}$ and $i_a$ belong to $[i_a]$, whence
$$
z_{S_{i_{a-1}}}\geq z_{S_{i_a}}+1.
$$
At step $i_1$, passing from $S_{i_1}$ to $S_0$ replaces $i_s$ by $i_1$, giving
$$
z_{S_0}+e\geq z_{S_{i_1}}+1.
$$
Since $S_{i_s}=S_0$, summing again gives $e\geq s$.
\end{proof}

\section{The optimal bound for the Siegel model}\label{Siegel_optimal_bound}

For $n=2g$ and $r=g$, Theorem~\ref{GLn_Iwahori_thm} gives the bound $g+1$. To obtain the same bound for the Siegel local model, we show that the subspace $W$ constructed in \S\ref{GLn_optimal_bound} can be chosen to be Lagrangian. The key point is that, for a self-dual strand, the choices in Lemma~\ref{lem_path} for the small paths also determine those for the large paths, and the two permutations in Lemma~\ref{matrix_lem} coincide.

\begin{thm}\label{Siegel_Iwahori_thm}
Let $\mathcal M$ be the standard Iwahori local model for $\mathrm{GSp}_{2g}$ associated with the cocharacter $\mu=(1^g,0^g)$. For $g\geq1$, the reduction map
$$
\mathcal M(\mathcal O)\longrightarrow\mathcal M(k)
$$
is surjective if and only if
$$
e\geq g+1.
$$
\end{thm}

In particular, $N(\mathcal M)=g+1$. This proves Conjecture~4.12 of~\cite{LiUniform}.

\subsection{Cutting a self-dual strand and constructing the lift}

We first prove the sufficiency of the bound in Theorem~\ref{Siegel_Iwahori_thm}. Assume that $e\geq g+1$. By Lemmas~\ref{orbit_one_point} and~\ref{GSp_subspace_version_lifting}, it suffices to construct, for each standard coordinate representative with coordinate sequence $(S_0,\ldots,S_{2g})$, a Lagrangian subspace $W\subset\Lambda_{2g}\otimes K$ whose lattice intersections recover this sequence.

\smallskip\noindent\emph{Reduction to a single self-dual strand.}
By Lemmas~\ref{classify_strands} and~\ref{paired_strand_lift}, we may treat the self-dual strands, the pairs of distinct dual strands and the singleton strands separately.

A singleton strand $j\to j$ and its unused dual index $j^*$ admit the lift $Kv_j$ in the coordinate plane spanned by $v_j$ and $v_{j^*}$. For a pair of distinct dual strands $\mathcal S,\mathcal S^*$, let $s$ be the number of vertices of $\mathcal S$ and $r_{\mathcal S}$ its rank. Since their supports are disjoint and have the same cardinality, $s\leq g$. As $0<r_{\mathcal S}<s$, we have
$$
\max\{r_{\mathcal S},s-r_{\mathcal S}\}+1\leq s\leq g.
$$
Theorem~\ref{GLn_Iwahori_thm} gives a lift of $\mathcal S$ on its support. By Lemma~\ref{paired_strand_lift}, adjoining its annihilator in the coordinate space of $\mathcal S^*$ gives a Lagrangian lift of the pair.

A self-dual strand on $2h$ vertices has rank $h$. Relabeling its support in increasing order identifies the involution $j\mapsto j^*$ with $j\mapsto 2h+1-j$. After omitting the repeated lattices arising from steps outside its support, we obtain the same lifting problem in genus $h$. Since $h+1\leq g+1$, we may assume that we are given a single self-dual strand $\mathcal S$ with support $\{1,\ldots,2g\}$.

\smallskip\noindent\emph{Cutting the strand.}
As in \S\ref{GLn_optimal_bound}, removing the arrows joining $\{1,\ldots,g\}$ and $\{g+1,\ldots,2g\}$ decomposes $\mathcal S$ into the small paths $P_1,\ldots,P_t$ and the large paths $Q_1,\ldots,Q_t$, numbered in increasing and decreasing order of their last vertices, respectively.

Since $\mathcal S$ is self-dual, replacing each vertex of a small path by its dual gives a large path with the arrows in the same direction. Since $j\mapsto j^*$ reverses the order of the indices, our numbering gives
$$
Q_\ell=P_\ell^*\qquad(1\leq\ell\leq t).
$$
In particular, the dual of the arrow
$$
\operatorname{last}(P_\ell)\longrightarrow
\operatorname{first}(Q_{\sigma(\ell)})
$$
is the arrow
$$
\operatorname{last}(Q_\ell)\longrightarrow
\operatorname{first}(P_{\sigma(\ell)}).
$$
By the definition of $\tau$ in \S\ref{path_section}, we obtain $\tau(\ell)=\sigma(\ell)$ for every $\ell$. Thus $\sigma=\tau$, and Lemma~\ref{matrix_lem} allows us to choose $T$ symmetric.

\smallskip\noindent\emph{Counting the ascending and descending arrows.}
The order $1,\ldots,g$ on the small paths corresponds under $j\mapsto j^*$ to the order $2g,\ldots,g+1$ on the large paths. Thus $P_\ell$ and $Q_\ell$ have the same numbers of ascending and descending arrows in their respective orders. As in \S\ref{GLn_optimal_bound}, let $A$ be the largest number of ascending arrows among all the paths. It is attained on a small path. Since the $t$ small paths contain exactly $g-t$ arrows, for every path with $\beta$ descending arrows we have
$$
A+\beta\leq g-t.
$$
This is~\eqref{eq_gl_budget} for $n=2g$ and $r=g$. In particular,
$$
e-A-\beta-t\geq1.
$$

\smallskip\noindent\emph{Applying Lemma~\ref{lem_path}.}
Since each path has at most $g$ vertices, we may apply Lemma~\ref{lem_path} to every small path $P_\ell$ to obtain
$$
V_{P_\ell}\subset K^{P_\ell},\qquad
\eta_{P_\ell}\colon K^{P_\ell}\longrightarrow K.
$$
We explain how these choices also give the required subspaces and linear functionals for the large paths.

For each $1\leq q\leq t$, the alternating form of Definition~\ref{local_model_GSp_def} induces an isomorphism
$$
K^{P_q}\longrightarrow(K^{Q_q})^\vee,\qquad
x\longmapsto\langle x,\,\cdot\,\rangle.
$$
It sends $v_j$ to $v_{j^*}^\vee$ for every $j\in P_q$. In particular, for $0\leq i\leq g$, it identifies
$$
K^{P_q}\cap(\Lambda_i\otimes\mathcal O)
\quad\text{with}\quad
(K^{Q_q})^\vee\cap p(\Lambda_{2g-i}\otimes\mathcal O)^\vee.
$$
Indeed, $j\leq i$ if and only if $j^*>2g-i$, so the two corresponding basis vectors carry the same power of $p$. Moreover, the self-duality condition gives
$$
Q_q\setminus S_{2g-i}=(S_i\cap P_q)^*.
$$
Thus both the lattices and the prescribed coordinates for $P_q$ in the original chain correspond to those for $Q_q$ in the reversed dual chain.

We may therefore take
$$
V_{Q_q}=\{\langle x,\,\cdot\,\rangle\mid x\in V_{P_q}\}
\subset(K^{Q_q})^\vee
$$
and define $\eta_{Q_q}\colon(K^{Q_q})^\vee\to K$ by
$$
\eta_{Q_q}(\langle x,\,\cdot\,\rangle)=\eta_{P_q}(x)
\qquad\text{for every }x\in K^{P_q}.
$$
As in \S\ref{GLn_optimal_bound}, we also regard $\eta_{Q_q}$ as a vector in $K^{Q_q}$ via the canonical isomorphism with its double dual. Explicitly,
$$
\eta_{Q_q}=\sum_{j\in P_q}\eta_{P_q}(v_j)v_{j^*}.
$$

\smallskip\noindent\emph{Joining the paths.}
We define $W$ by~\eqref{eq_gl_glue} with the above choices of $V_{P_\ell},\eta_{P_\ell},V_{Q_q},\eta_{Q_q}$ and $T$. More explicitly, a vector
$$
\sum_{\ell=1}^t x_\ell+\sum_{q=1}^t z_q,\qquad
x_\ell\in K^{P_\ell},\quad z_q\in K^{Q_q},
$$
belongs to $W$ if and only if $x_\ell\in V_{P_\ell}$ for every $\ell$ and, for each $1\leq q\leq t$,
\refstepcounter{equation}\label{eq_siegel_glue}
$$
\langle x'_q,z_q\rangle
=\pi^A\left(\sum_{\ell=1}^t T_{q\ell}\eta_{P_\ell}(x_\ell)\right)
\eta_{P_q}(x'_q)
\qquad\text{for every }x'_q\in V_{P_q}.
\leqno\textup{(\theequation)}
$$
Indeed, this follows by taking $y=\langle x'_q,\,\cdot\,\rangle$ in~\eqref{eq_gl_glue}.

For fixed $x_1,\ldots,x_t$, each $z_q$ is determined up to an element of $V_{Q_q}^\perp$. Since $\dim_K V_{Q_q}=\dim_K V_{P_q}$, the dimension calculation in \S\ref{GLn_optimal_bound} gives
$$
\dim_K W
=\sum_{q=1}^t\bigl(\dim_K V_{P_q}+|Q_q|-\dim_K V_{Q_q}\bigr)
=\sum_{q=1}^t|Q_q|=g.
$$

It remains to check that $W$ is isotropic. Let
$$
w=\sum_{\ell=1}^t x_\ell+\sum_{q=1}^t z_q,\qquad
w'=\sum_{\ell=1}^t x'_\ell+\sum_{q=1}^t z'_q
$$
be two elements of $W$. Since $Q_q=P_q^*$, the space $K^{P_q}$ pairs trivially with $K^{Q_\ell}$ for $\ell\neq q$. It follows from~\eqref{eq_siegel_glue} that
$$
\begin{aligned}
\langle w,w'\rangle
&=\sum_{q=1}^t\bigl(\langle x_q,z'_q\rangle-\langle x'_q,z_q\rangle\bigr)\\
&=\pi^A\sum_{q,\ell=1}^t(T_{\ell q}-T_{q\ell})
\eta_{P_\ell}(x_\ell)\eta_{P_q}(x'_q)\\
&=0,
\end{aligned}
$$
where the last equality follows from the symmetry of $T$. Thus $W$ is Lagrangian.

\subsection{Verification at the lattices}

By Lemma~\ref{GSp_subspace_version_lifting}, it suffices to verify the prescribed reductions for $0\leq i\leq g$. Since $W$ is defined by~\eqref{eq_gl_glue}, the verification for $0\leq i\leq r$ in \S\ref{GLn_optimal_bound} applies with $r=g$. We recall the three steps of that argument.

Fix $0\leq i\leq g$ and let $j$ be the number of small paths whose last vertices are at most $i$. By our numbering, these are precisely $P_1,\ldots,P_j$.

\smallskip\noindent\emph{(1) The coordinates on the small paths.}
For $\ell>j$, condition~(2) of Lemma~\ref{lem_path} gives the prescribed coordinates on $P_\ell$ from the reduction of $V_{P_\ell}\cap(\Lambda_i\otimes\mathcal O)$. For $x_\ell$ in this intersection, taking all other small path components to be zero, we may choose
$$
z_q=\pi^A T_{q\ell}\eta_{P_\ell}(x_\ell)\eta_{Q_q}
\in p\pi\mathcal O^{Q_q}.
$$
Indeed, $\eta_{P_\ell}(x_\ell)\in p\pi^{-A}\mathcal O$ and $T_{q\ell}\in\pi\mathcal O$. Since $K^{Q_q}\cap(\Lambda_i\otimes\mathcal O)=p\mathcal O^{Q_q}$, all these components vanish upon reduction.

For $\ell\leq j$, condition~(3) of Lemma~\ref{lem_path} gives the prescribed coordinates from the reduction of
$$
\ker(\eta_{P_\ell}|_{V_{P_\ell}})\cap(\Lambda_i\otimes\mathcal O).
$$
Every vector in this intersection satisfies~\eqref{eq_siegel_glue} with all other components equal to zero.

\smallskip\noindent\emph{(2) The initial coordinates on the large paths.}
By the last assertion of Lemma~\ref{lem_path}, the reduction of $V_{Q_q}\cap(\mathcal O^{Q_q})^\vee$ is indexed by $Q_q\setminus S_0$. Taking the annihilator of this direct summand commutes with reduction. Thus the vectors $pz$ with $z\in V_{Q_q}^\perp\cap\mathcal O^{Q_q}$ give precisely the indices in $S_0\cap Q_q$ in the lattice basis $(pv_h)_{h\in Q_q}$.

\smallskip\noindent\emph{(3) The additional coordinates on the large paths.}
Since no vertex of a large path is removed during the first $g$ steps, the additional indices are precisely the first vertices of $Q_{\sigma(1)},\ldots,Q_{\sigma(j)}$. For each $q\in\{\sigma(1),\ldots,\sigma(j)\}$, choose $d$ as in \S\ref{GLn_optimal_bound} so that $d_\ell=0$ for $\ell>j$ and $Td\in\mathcal O^t$ reduces to the $q$-th standard basis vector. Conditions~(1) and~(2) of Lemma~\ref{matrix_lem} ensure that such a choice is possible and that $\pi^td\in\mathcal O^t$.

We now use~\eqref{eq_gl_witness}. For $\ell\leq j$, writing $\beta_\ell$ for the number of descending arrows of $P_\ell$, we have
$$
v_\pi(p\pi^{-A-\beta_\ell}d_\ell)
\geq e-A-\beta_\ell-t\geq1.
$$
Thus all the small path components vanish upon reduction. The large path components are $z_h=p(Td)_h\eta_{Q_h}$. In the basis $(pv_k)_{k\in Q_h}$, their coordinates are those of $(Td)_h\eta_{Q_h}$ in the basis $(v_k)_{k\in Q_h}$. By condition~(1) of Lemma~\ref{lem_path}, only the component on $Q_q$ has nonzero reduction, giving the first vertex of $Q_q$.

This accounts for all $g$ indices in $S_i$. Since $W\cap(\Lambda_i\otimes\mathcal O)$ is a direct summand of rank $g$, its image in $\Lambda_i\otimes k$ is the prescribed coordinate subspace. The remaining steps follow from Lemma~\ref{GSp_subspace_version_lifting}. Taking orthogonal direct sums as in Lemma~\ref{paired_strand_lift} and applying Lemma~\ref{orbit_one_point} completes the proof of sufficiency in Theorem~\ref{Siegel_Iwahori_thm}.

\begin{ex}\label{Siegel_six_vertices_example}
We retain the small path $P$ of Example~\ref{GLn_six_vertices_example} and take $Q=P^*$. Thus
$$
P\colon 1\longrightarrow3\longrightarrow2,\qquad
Q\colon 6\longrightarrow4\longrightarrow5.
$$
Joining the two paths by $2\to6$ and $5\to1$ gives a self-dual strand of rank $3$. Assume that $e\geq4$.

As in Example~\ref{GLn_six_vertices_example}, we have $A=1$, $T=(\pi)$ and
$$
V_P=Ku_1\oplus Kv_2,\qquad u_1=v_1+\pi v_3,\qquad
\eta_P(x_1u_1+x_2v_2)=x_1-\pi x_2.
$$
The isomorphism $K^P\simeq(K^Q)^\vee$ gives
$$
V_Q=K(v_6^\vee+\pi v_4^\vee)\oplus Kv_5^\vee,\qquad
\eta_Q=v_6-\pi v_5.
$$
Writing $x=x_1u_1+x_2v_2$ and $z=z_4v_4+z_5v_5+z_6v_6$, we see that $x+z\in W$ if and only if
$$
z_6+\pi z_4=\pi^2(x_1-\pi x_2),\qquad
z_5=-\pi^3(x_1-\pi x_2).
$$
Collecting the coefficients of $x_1,x_2,z_4$, we obtain $W=Kw_1\oplus Kw_2\oplus Kw_4$, where
$$
\begin{aligned}
w_1&=v_1+\pi v_3+\pi^2v_6-\pi^3v_5,\\
w_2&=v_2-\pi^3v_6+\pi^4v_5,\\
w_4&=v_4-\pi v_6.
\end{aligned}
$$
Here $V_Q^\perp=Kw_4$ and $w_P=\pi w_1+w_2=\pi v_1+v_2+\pi^2v_3$ spans $\ker(\eta_P|_{V_P})$.

The following table gives an $\mathcal O$-basis of each lattice intersection for $0\leq i\leq3$.
$$
\begin{array}{c|c@{\qquad}c@{\qquad}c|c}
i & \multicolumn{3}{c|}{\text{Basis of }W\cap(\Lambda_i\otimes\mathcal O)} & S_i\\ \hline
0 & pw_1 & pw_2 & pw_4 & \{1,2,4\}\\
1 & pw_2 & (p/\pi)w_1 & pw_4 & \{2,3,4\}\\
2 & (p/\pi^2)w_P & pw_4 & -(p/\pi^3)w_2 & \{3,4,6\}\\
3 & w_P & pw_4 & -(p/\pi^3)w_2 & \{2,4,6\}
\end{array}
$$
In particular, at step $2$ the vector
$$
-\frac p{\pi^3}w_2=-\frac p{\pi^3}v_2+pv_6-\pi pv_5
$$
reduces to the coordinate vector of index $6$, realizing the replacement $2\to6$. The remaining steps are determined by self-duality.
\end{ex}

\subsection{Pl\"ucker valuations and optimality}

\begin{proof}[Proof of the necessity in Theorem~\ref{Siegel_Iwahori_thm}]
The strand used in the proof of necessity in Theorem~\ref{GLn_Iwahori_thm} for $n=2g$ and $r=g$ is
$$
1\longrightarrow\cdots\longrightarrow g
\longrightarrow 1^*\longrightarrow\cdots\longrightarrow g^*
\longrightarrow1.
$$
For $g=1$ this means $1\to2\to1$. Replacing every vertex by its dual rotates the cycle by $g$ places. The coordinate sequence $([2g]\setminus S_{2g-i}^*)_{0\leq i\leq 2g}$ therefore has the same arrows as $(S_0,\ldots,S_{2g})$, since reversing the steps and taking complements preserves the direction of the replacements. By Lemma~\ref{strand_sequence_same} the two sequences coincide. Thus we obtain an $\mathbb F_p$-point of the Siegel local model, as in~\cite[\S4.2]{LiUniform}.

We recall the coordinate sets of this point for later use. During the first $g$ steps the indices $g+1,\ldots,2g-1$ remain unchanged, and the remaining index runs through $1,\ldots,g,2g$. Thus
$$
S_i=\{i+1\}\cup\{g+1,\ldots,2g-1\}\quad(0\leq i<g),\qquad
S_g=\{g+1,\ldots,2g\}.
$$
Every lift of this point in the Siegel local model gives a lift of the same point in the general linear local model. The comparisons in the proof of Theorem~\ref{GLn_Iwahori_thm} give
$$
z_{S_g}\geq z_{S_0}+g,\qquad z_{S_0}+e\geq z_{S_g}+1.
$$
It follows that $e\geq g+1$. This completes the proof of Theorem~\ref{Siegel_Iwahori_thm}.
\end{proof}

\subsection{The optimal bound at parahoric level}\label{Siegel_parahoric}

By~\cite[Lemma~2.3]{LiUniform}, the bound in Theorem~\ref{Siegel_Iwahori_thm} suffices at every parahoric level. As in \S\ref{GLn_parahoric}, we now determine the optimal bound for each fixed parahoric level.

We index the standard parahoric subgroups of $\mathrm{GSp}_{2g}(\mathbb Q_p)$ by the nonempty subsets of $\{0,\ldots,g\}$. Fix such a subset
$$
I=\{i_1,\ldots,i_m\},\qquad 0\leq i_1<\cdots<i_m\leq g.
$$
This corresponds to taking $J=I\cup(-I)$ in the notation of~\cite[\S3.1.2]{Hai05}.
In the lattice chain
$$
\Lambda_0\subsetneq\Lambda_1\subsetneq\cdots\subsetneq\Lambda_{2g}
$$
of \S\ref{lattice_section}, we retain the steps $i$ and $2g-i$ for each $i\in I$. Thus the first and last retained steps are $i_1$ and $2g-i_1$, respectively.

As in \S\ref{GLn_parahoric}, for any two consecutive retained steps $a<b$ we take the transition map
$$
\alpha_{a,b}=\alpha_{b-1}\circ\cdots\circ\alpha_a
\colon\Lambda_a\hookrightarrow\Lambda_b,
$$
which is the natural inclusion under the lattice embeddings.

Recall that $\Lambda_0=p\Lambda_{2g}$, so multiplication by $p$ gives an isomorphism $\Lambda_{2g}\xrightarrow{\sim}\Lambda_0$ identifying the chosen bases. If $0\in I$, we use this isomorphism to identify the two ends of the chain, as in \S\ref{GLn_parahoric}. If $0\notin I$, we have one further transition from the last retained step $2g-i_1$ to the first retained step $i_1$. Its map $\alpha_{2g-i_1,i_1}$ is the composite
$$
\Lambda_{2g-i_1}\hookrightarrow\Lambda_{2g}
\xrightarrow{\times p}\Lambda_0\hookrightarrow\Lambda_{i_1}.
$$
This combines the steps $2g-i_1+1,\ldots,2g$ and $1,\ldots,i_1$ of the Iwahori chain into a single transition. In particular, for $I=\{g\}$ the only transition is multiplication by $p$ on $\Lambda_g$.

\begin{dfn}\label{local_model_GSp_parahoric_def}
The standard parahoric local model $\mathcal M_I$ for $\mathrm{GSp}_{2g}$ associated with $\mu=(1^g,0^g)$ is the scheme over $\mathbb Z_p$ whose $R$-points, for a $\mathbb Z_p$-algebra $R$, are tuples of locally direct summands $W_i\subset\Lambda_i\otimes R$ of rank $g$ at the retained steps satisfying
$$
W_{2g-i}=W_i^\perp,\qquad
(\alpha_{a,b}\otimes 1)(W_a)\subseteq W_b
$$
for every $i\in I$ and every transition from $a$ to $b$ described above. If $0\in I$, we also require that $W_{2g}=W_0$ under the identification $\Lambda_{2g}\xrightarrow{\times p}\Lambda_0$ induced by multiplication by $p$. Here the perpendicular is taken with respect to the same pairing as in Definition~\ref{local_model_GSp_def}.
\end{dfn}

For this description, see~\cite[\S2]{GoSp} and~\cite[\S2.2]{PRS}.

The analogue of Lemma~\ref{GSp_subspace_version_lifting} for the partial lattice chain follows by the same argument. A lift of a point $(W_i)\in\mathcal M_I(k)$ over $\mathcal O$ amounts to a Lagrangian subspace $W\subset\Lambda_{2g}\otimes K$ such that the reduction of $W\cap(\Lambda_i\otimes\mathcal O)$ is $W_i$ for every $i\in I$. The reductions at the remaining retained steps are then determined by duality.

Recall that the closure of the standard alcove in the reduced Bruhat--Tits building of $\mathrm{GSp}_{2g}$ has $g+1$ vertices, indexed by $0,\ldots,g$, of which precisely $0$ and $g$ are hyperspecial. The subset $I$ specifies the vertices of the closure of the corresponding facet. We shall see that the optimal ramification bound depends only on $m=|I|$ and on whether $I$ contains at least one hyperspecial vertex.

\begin{thm}\label{Siegel_parahoric_thm}
Let $\mathcal M_I$ be as in Definition~\ref{local_model_GSp_parahoric_def}. The reduction map $\mathcal M_I(\mathcal O)\to\mathcal M_I(k)$ is surjective if and only if
$$
e\geq N(\mathcal M_I)=
\begin{cases}
m,& I\cap\{0,g\}\neq\varnothing,\\
m+1,& I\cap\{0,g\}=\varnothing.
\end{cases}
$$
\end{thm}

\begin{proof}
For $I=\{0\}$ or $\{g\}$ the assertion follows from the smoothness of the Lagrangian Grassmannian. For $I=\{0,\ldots,g\}$ it is precisely Theorem~\ref{Siegel_Iwahori_thm}. We may therefore exclude these cases.

As in \S\ref{GLn_parahoric}, it suffices by~\cite[Lemma~2.2 and the proof of Lemma~2.3]{LiUniform} to lift the coordinate points. Fix such a point and write $S_i$ for its coordinate set at each retained step $i$.

For each transition from $a$ to $b$, let $B_{a,b}$ be the set of indices on which $\alpha_{a,b}$ acts by multiplication by $p$ in the chosen bases. Explicitly,
$$
B_{a,b}=
\begin{cases}
\{a+1,\ldots,b\},&a<b,\\
\{a+1,\ldots,2g\}\cup\{1,\ldots,b\},&a\geq b.
\end{cases}
$$
The second case occurs only for the transition from $2g-i_1$ to $i_1$ when $0\notin I$. Since $\alpha_{a,b}$ kills precisely the basis vectors indexed by $B_{a,b}$ upon reduction, the conditions on the coordinate sets are
$$
|S_i|=g,\qquad S_{2g-i}=[2g]\setminus S_i^*,\qquad
S_a\setminus B_{a,b}\subseteq S_b,
$$
together with $S_{2g}=S_0$ if $0\in I$.

\smallskip\noindent\emph{Sufficiency.}
Assume that $e$ satisfies the inequality in the statement of the theorem.
We adapt the directed graph construction of \S\ref{GLn_parahoric} so that the resulting collection of strands is stable under duality. We take one vertex for each transition. In particular, if $0\notin I$, the transition from $2g-i_1$ to $i_1$ gives a single vertex.

The sets $B_{a,b}$ partition $[2g]$. Hence an index $j$ can be removed only at the unique transition for which $j\in B_{a,b}$. Starting at $S_{i_1}$ and following all the transitions, we return to $S_{i_1}$. It follows that each index whose membership changes is removed once and inserted once.

For each such index $j$, draw an edge labeled $j$ from the transition at which it is inserted to the transition at which it is removed. At the vertex corresponding to the transition from $a$ to $b$, the incoming and outgoing edges are labeled by the elements of
$$
S_a\setminus S_b
\qquad\text{and}\qquad
S_b\setminus S_a,
$$
respectively. Since $|S_a|=|S_b|=g$, the indegree and outdegree of each vertex agree.

The dual of the transition from $a$ to $b$ is the transition from $2g-b$ to $2g-a$. Indeed, we have
$$
B_{2g-b,2g-a}=B_{a,b}^*.
$$
Moreover, the self-duality condition on the coordinate sets gives
$$
\begin{aligned}
S_{2g-b}\setminus S_{2g-a}&=(S_a\setminus S_b)^*,\\
S_{2g-a}\setminus S_{2g-b}&=(S_b\setminus S_a)^*.
\end{aligned}
$$
Thus an index removed at a transition has its dual removed at the dual transition, and similarly for insertion. Consequently, the involution sends the edge labeled $j$ to the edge labeled $j^*$ and preserves the direction of the edges.

Form the quotient graph by identifying each transition with its dual and each edge with its dual. At a vertex corresponding to two distinct dual transitions, the indegree and outdegree in the quotient are those of either transition. At a fixed transition both degrees are halved, since no edge is fixed. Thus the quotient graph again has equal indegree and outdegree at each vertex. As in \S\ref{GLn_parahoric}, we may partition its edges into simple directed cycles, allowing cycles of length one.

We first determine the number of vertices of the quotient graph. For $1\leq a<m$, the transition from $i_a$ to $i_{a+1}$ and its dual form a pair of distinct transitions. This gives $m-1$ pairs. The only remaining transitions are the following.
\begin{itemize}
\item If $0\notin I$, there is a transition from $2g-i_1$ to $i_1$.
\item If $g\notin I$, there is a transition from $i_m$ to $2g-i_m$.
\end{itemize}
Recall that the dual of the transition from $a$ to $b$ is the transition from $2g-b$ to $2g-a$. Thus a transition is fixed under duality if and only if $a+b=2g$. In particular, each of the two additional transitions described above, whenever it occurs, is fixed under duality.

Since each pair of distinct dual transitions contributes one vertex to the quotient graph and each fixed transition also contributes one vertex, the number of vertices of the quotient graph is
$$
\begin{cases}
m-1,& \text{if }0,g\in I,\\
m,& \text{if exactly one of }0,g\text{ belongs to }I,\\
m+1,& \text{if }0,g\notin I.
\end{cases}
$$
In particular, the quotient graph has at most $m$ vertices whenever $I$ contains at least one hyperspecial vertex.

Consider a simple directed cycle of length $s$ in the quotient graph. We describe the cycles lying above it in the original graph.

If the cycle passes through a fixed transition, start there and follow the edges of the cycle, choosing at each step a representative of the next edge with the required initial vertex. After one circuit we return to the starting transition, since it is fixed. This gives a simple directed cycle of length $s$. Its dual gives a second cycle with disjoint edge labels. Together they exhaust the edges above the given cycle.

If the cycle avoids the fixed transitions, then $s\leq m-1$. Starting at either of the two transitions above a vertex, we return after one circuit either to the starting transition or to its dual. In the first case we again obtain a pair of distinct dual cycles of length $s$. In the second case we continue along the duals of the edges just traversed. This gives a single self-dual simple cycle of length $2s$, since the second circuit visits the other transition above each vertex of the quotient cycle.

As in \S\ref{GLn_parahoric}, we draw the arrow $j\to j'$ whenever a cycle enters a transition along the edge labeled $j$ and leaves it along the edge labeled $j'$. The resulting strands have disjoint supports and occur in dual pairs or are self-dual. All edges labeled by elements of $B_{a,b}$ end at the transition from $a$ to $b$. Since the cycles are simple, each strand has at most one vertex in each $B_{a,b}$. An index present at every retained step gives a singleton strand, and its dual is absent at every retained step.

We may now proceed strand by strand as in the proof of Theorem~\ref{GLn_parahoric_thm}. Since each strand has at most one vertex in each $B_{a,b}$, restricting the lattice chain to its coordinate support, omitting repetitions and relabeling the indices in increasing order gives the standard Iwahori lattice chain on its support. The prescribed coordinate sets are recovered by the same argument as in \S\ref{GLn_parahoric}.

For a pair of distinct dual strands on $s$ vertices each, we have $s\leq e$ by the bound on the number of vertices of the quotient graph. Thus Theorem~\ref{GLn_Iwahori_thm} and Lemma~\ref{paired_strand_lift} give a Lagrangian lift on their combined support.

For a self-dual strand on $2s$ vertices, the relabeling preserves the duality of the indices, since the support is stable under $*$ and $*$ reverses the order of the indices. Moreover, such a strand arises from a simple directed cycle of length $s$ in the quotient graph avoiding all fixed transitions. Hence $s+1\leq m\leq e$, and Theorem~\ref{Siegel_Iwahori_thm} gives a Lagrangian lift on its support.

Taking the orthogonal direct sum of these lifts, together with the coordinate lines corresponding to the singleton strands, proves sufficiency.

\smallskip\noindent\emph{Necessity.}
We use the same $\mathbb F_p$-point as in the proof of Theorem~\ref{Siegel_Iwahori_thm}, retaining only the prescribed steps. Suppose that this point admits a lift over $\mathcal O$, and let $W\subset\Lambda_{2g}\otimes K$ be the corresponding Lagrangian subspace. As observed in \S\ref{GLn_parahoric}, the proof of Proposition~\ref{prop_minors} uses only the prescribed reduction at the step under consideration. We may therefore apply it at every retained step without making any assumption on the reductions at the omitted steps.

Recall that the coordinate sets of this point at the first $g+1$ steps of the Iwahori chain are
$$
S_i=\{i+1\}\cup\{g+1,\ldots,2g-1\}\qquad(0\leq i<g),
$$
and
$$
S_g=\{g+1,\ldots,2g\}.
$$
For any $i<j$ in $I$, passing from $S_i$ to $S_j$ replaces $i+1$ by $j+1$ if $j<g$, and by $2g$ if $j=g$. Both indices exceed $i$, and exactly one of them belongs to $[j]$. Comparing at steps $i$ and $j$, respectively, gives
$$
z_{S_j}\geq z_{S_i}+1,\qquad
z_{S_i}+e\geq z_{S_j}+1.
$$
For $m\geq2$, applying the first inequality to consecutive elements of $I$ and the second to $i_1,i_m$ gives $e\geq m$. This proves necessity when $I$ contains at least one hyperspecial vertex.

Suppose now that $0,g\notin I$. By self-duality, for every $i\in I$ we have
$$
S_{2g-i}=\{1\}\cup\bigl(\{g+1,\ldots,2g\}\setminus\{2g-i\}\bigr).
$$
We compare the coordinate sets cyclically in the order
$$
S_{i_1},\ldots,S_{i_m},\quad
S_{2g-i_1},\ldots,S_{2g-i_m},\quad S_{i_1}.
$$
For $1\leq a<m$, passing from $S_{2g-i_a}$ to $S_{2g-i_{a+1}}$ replaces $2g-i_{a+1}$ by $2g-i_a$, both of which belong to $[2g-i_a]$. Thus, as for the first $m$ sets, we obtain
$$
z_{S_{2g-i_{a+1}}}\geq z_{S_{2g-i_a}}+1.
$$

In each of the two remaining comparisons, two indices are removed and two are inserted. At step $i_m$, passing from $S_{i_m}$ to $S_{2g-i_1}$ replaces $i_m+1,2g-i_1$ by $1,2g$. At step $2g-i_m$, passing from $S_{2g-i_m}$ to $S_{i_1}$ replaces $1,2g$ by $i_1+1,2g-i_m$. In each case the number of indices at most the step under consideration increases by one. Hence Proposition~\ref{prop_minors} gives
$$
z_{S_{2g-i_1}}+e\geq z_{S_{i_m}}+2,\qquad
z_{S_{i_1}}+e\geq z_{S_{2g-i_m}}+2.
$$
Summing all the comparisons gives
$$
2e\geq2(m-1)+4=2(m+1).
$$
This also covers $m=1$, when only the last two comparisons occur. Thus $e\geq m+1$, as required.
\end{proof}

\end{document}